\documentclass[a4paper,reqno,11pt]{amsart}

\usepackage{amsmath,amsthm,amssymb}
\usepackage{mathtools}
\usepackage{thmtools}

\usepackage[foot]{amsaddr}

\usepackage[T1]{fontenc}
\usepackage{dsfont}
\usepackage{bm}
\usepackage{mathrsfs}
\usepackage{yfonts}

\usepackage{graphicx}
\usepackage{pict2e}
\usepackage{float}
\usepackage{subcaption}

\usepackage{booktabs}
\usepackage{cellspace}
\usepackage[shortlabels]{enumitem}
\usepackage{comment}
\usepackage{xspace}
\usepackage{xstring}
\usepackage{refcount}

\usepackage[dvipsnames]{xcolor}

\usepackage[longnamesfirst,numbers,sort&compress]{natbib}
\usepackage[hidelinks]{hyperref}
\usepackage{cleveref}

\usepackage{tikz}

\usepackage{changepage}

\usetikzlibrary{
    fit,
    backgrounds,
    matrix,
    arrows.meta,
    calc,
    arrows,
    positioning,
    decorations,
    decorations.pathmorphing,
    decorations.pathreplacing,
    decorations.shapes,
    decorations.text,
    decorations.markings,
    decorations.fractals,
    decorations.footprints,
    patterns.meta
}

\tikzset{
    vertex/.style = {
        circle,
        fill=black,
        minimum size=6pt,
        inner sep=0pt,
        outer sep=3pt
    },
    mvertex/.style = {
        circle,
        fill=black,
        minimum size=5pt,
        inner sep=0pt,
        outer sep=2pt
    },
    svertex/.style = {
        circle,
        fill=black,
        minimum size=3pt,
        inner sep=0pt,
        outer sep=2pt
    },
    vsvertex/.style = {
        circle,
        fill=black,
        minimum size=2pt,
        inner sep=0pt,
        outer sep=2pt
    },
    labelledvertex/.style = {
        circle,
        fill=none,
        draw,
        very thick,
        inner sep=2pt,
        outer sep=2pt
    },
    Xrect/.style = {
        rectangle,
        fill=none,
        draw,
        very thick,
        minimum width=1.2cm,
        minimum height=0.8cm,
        outer sep=0pt
    }
}

\tikzset{
    edge/.style = {
        line width=2.2pt
    },
    vtarc/.style = {
        line width=2.2pt,
        ->,
        > = latex
    },
    tarc/.style = {
        thick,
        ->,
        > = latex
    },
    sarc/.style = {
        thin,
        ->,
        > = latex
    },
    tdigon/.style = {
        line width=2.2pt,
        <->,
        > = latex
    },
    digon/.style = {
        thick,
        <->,
        > = latex
    },
    bigvertex/.style = {
        shape=circle,
        draw
    }
}

\tikzset{
    ledge/.style = {gray},
    tedge/.style = {thick},
    vtedge/.style = {line width=1.3pt},
    stedge/.style = {line width=2.2pt}
}

\definecolor{g-blue}{rgb}{0.0, 0.5, 1.0}
\definecolor{g-green}{rgb}{0.3, 0.8, 0.3522}

\newtheorem{theorem}{Theorem}
\newtheorem{lemma}[theorem]{Lemma}

\newtheorem{proposition}[theorem]{Proposition}

\newtheorem{claim}{Claim}[theorem]
\newcounter{oldthm}

\makeatletter

\def\@extractthmnum#1.#2{#2}

\newenvironment{claimlabeled}[1][\@nil]{%
    \setcounter{oldthm}{\value{theorem}}%
    \def\tmp{#1}%
    \ifx\tmp\@nnil
    \else
        ~\refused{#1}%
        \setcounter{theorem}{\getrefnumber{#1}}%
    \fi
    \begin{claim}%
}{%
    \ifx\tmp\@nnil
    \else
        \setcounter{theorem}{\value{oldthm}}%
    \fi
    \end{claim}
}

\makeatother

\newtheorem{subclaim}{Subclaim}[claim]

\theoremstyle{definition}

\newtheorem*{problem*}{Problem}
\newtheorem{problem}[theorem]{Problem}

\newenvironment{proofclaim}[1][Proof of claim]
  {\begin{proof}[#1]}
  {\end{proof}}

\newenvironment{proofsubclaim}[1][Proof of subclaim]
  {\begin{proof}[#1]}
  {\end{proof}}

\newenvironment{case}[1]
{\par\medskip\noindent\textbf{Case #1.} \itshape}
{\par\medskip}

\newenvironment{indentblock}
{\begin{adjustwidth}{2\parindent}{0pt}}
{\end{adjustwidth}}

\newcommand{\EE}{\mathbb{E}}
\newcommand{\PP}{\mathbb{P}}

\newcommand{\Lcal}{\mathcal{L}}
\newcommand{\Mcal}{\mathcal{M}}

\newcommand{\Rcal}{\mathcal{R}}
\newcommand{\Tcal}{\mathcal{T}}

\newcommand{\rev}[1]{%
    {\rm rev}(#1)
}

\newcommand{\rhoe}{\rho_{\rm e}}

\newcommand{\dicut}{\mathscr{P}}
\newcommand{\dicutbis}{\mathscr{B}}
\newcommand{\minedges}{\mathscr{C}}

\newcommand{\diff}{\partial}

\renewcommand{\epsilon}{\varepsilon}
\renewcommand{\emptyset}{\varnothing}
\renewcommand{\tilde}{\widetilde}
\renewcommand{\phi}{\varphi}

\let\ge\geqslant
\let\leq\leqslant
\let\geq\geqslant

\hypersetup{
    pdftitle={Maximum cuts of tournaments},
    colorlinks,
    linkcolor={red!50!black},
    citecolor={blue!50!black},
    urlcolor={blue!80!black}
}

\title{Maximum cuts of tournaments}

\author[K. Kawarabayashi]{Ken-ichi Kawarabayashi}
\address[K. Kawarabayashi]{National Institute of Informatics, The University of Tokyo, Tokyo, Japan}
\email{k\_keniti@nii.ac.jp}

\author[L. Picasarri-Arrieta]{Lucas Picasarri-Arrieta}
\address[L. Picasarri-Arrieta]{National Institute of Informatics, Tokyo, Japan}
\email{lpicasarr@nii.ac.jp}

\author[C. Zu]{Chunlei Zu\textsuperscript{*}}
\address[C. Zu]{National Institute of Informatics, Tokyo, Japan}
\email{chunleizu@nii.ac.jp}

\thanks{\textsuperscript{*}Corresponding author. \\ \indent Research supported by JSPS Kakenhi 26K21777 and JP25K24465 and by JST ASPIRE JPMJAP2302.}

\begin{document}

\begin{abstract}
    Let $T$ be a tournament on $n$ vertices. We denote by $\dicut(T)$  the largest $c\in \mathbb{N}$ such that $T$ admits a vertex-partition $(X,Y)$ with at least $c$ arcs in each direction between $X$ and $Y$. 
    Similarly, we denote by $\dicutbis(T)$ the largest $c\in \mathbb{N}$ such that $T$ admits a vertex-partition $(X,Y)$ with $\big||X|-|Y|\big| \leq 1$ and at least $c$ arcs in each direction between $X$ and~$Y$.
    
    We establish lower bounds on $\dicut(T)$ and $\dicutbis(T)$. 
    More precisely, we show that if $n$ is even then
    $
        \dicut(T) \geq \dicutbis(T) \geq \tfrac{1}{8}n^2 - \tfrac{1}{4}n,
    $
    and if $n$ is odd then
    $
        \dicut(T) \geq \tfrac{1}{8}n^2 - \tfrac{1}{4}n + \tfrac{3}{8} n^{2/3} - O(n^{1/3}) 
    $
    and
    $
        \dicutbis(T) \geq \tfrac{1}{8}n^2 - \tfrac{1}{4}n + \tfrac{1}{2} \sqrt{n} - 3
    $.
    
    All three bounds are asymptotically tight. For every even integer $n$, we construct a tournament $T$ on $n$ vertices with 
    $\dicut(T) = \tfrac{1}{8}n^2 -\tfrac{1}{4}n$.
    For every odd integer $n$ we construct tournaments $T_1$ and $T_2$ on $n$ vertices such that
    $\dicut(T_1) \leq \tfrac{1}{8}n^2 - \tfrac{1}{4}n + (\tfrac{3}{8}+o(1))n^{2/3} 
    $ and
    $
        \dicutbis(T_2) \leq \tfrac{1}{8}n^2 - \tfrac{1}{4}n + (\tfrac{1}{2} +o(1))\sqrt{n}$.
    We further show that, for infinitely many odd integers $n$, our lower bound on $\dicutbis(T)$ differs by less than $3$ from the optimal value.
\end{abstract}

\maketitle

\section{Introduction}

A {\it cut} of a graph $G$ is a set of edges corresponding to all edges between $X$ and $V(G)\setminus X$ for some subset $X$ of vertices. A naive greedy procedure shows that every graph $G$ with $m$ edges admits a cut $F$ of size $|F|\geq \tfrac{1}{2}m$. A seminal result of Edwards~\cite{edwardsCJM25,edwardsPCSGT75} states that this bound can be strengthened to 
\[
|F|\geq \tfrac{1}{2}m + \tfrac{1}{8}(\sqrt{8m+1}-1),
\]
which is tight for infinitely many values of $m$. Answering a question of Erd\H{o}s~\cite{erdos1995some}, Alon~\cite{alonComb16} went one step further and showed that, for infinitely many values of $m$, this bound can be strengthened to 
\[
|F|\geq \tfrac{1}{2}m + \tfrac{1}{\sqrt{8}}\sqrt{m}+\Omega(m^{1/4}),
\]
and showed that this is best possible up to the multiplicative constant in the third-order term. These results attracted a lot of attention and initiated an active line of research, aiming to either strengthen or generalise these bounds. For instance, Bollob\'as and Scott~\cite{bollobasComb19,bollobasCC10} obtained that the cut $F$ guaranteed by Edwards' result can be chosen in such a way that each side of the cut induces at most
$
    \tfrac{1}{4}m + \tfrac{1}{16}(\sqrt{8m+1}-1)
$
edges.

Following this direction, many works focus on the existence of partitions that optimise several parameters at the same time. Such problems are now called {\it judicious partitioning problems}.
For instance, Lee, Loh, and Sudakov~\cite{leeJCTB103} studied {\it bisections}, where a bisection of a graph is a partition $(X,Y)$ of its vertex-set such that $|X|$ and $|Y|$ differ by at most $1$. 
They showed that, for every even integer $\delta\geq 2$, every graph $G$ with $m$ edges and minimum degree at least $\delta$ admits a bisection $(V_1,V_2)$ with
$|E(G[V_i])| \leq \left(\tfrac{1}{4} + \tfrac{1}{4(\delta+1)} +o(1)\right)m$,
for $i\in \{1,2\}$.
For further results on judicious partitioning problems, the interested reader is referred to~\cite{xuCPC20} and the surveys~\cite{bollobasCC10,bollobasRSA21, scottBOOK2005, xuAM45}.

\subsection{Partitions of digraphs}

Another natural direction towards generalising Edwards' bound is to consider directed graphs (digraphs for short).
Our notation on digraphs follows~\cite{bang2009}.
In particular, $V(D)$ and $A(D)$ denote the vertex-set and arc-set of $D$, respectively.
For a digraph $D$ and two disjoint subsets $X,Y\subseteq V(D)$,
let $e_D(X,Y)$ denote the number of arcs going from $X$ to $Y$.
It is direct, using Edwards' bound and the fact that any cut in a digraph has at least half of its arcs oriented in the same direction, that every digraph $D$ with $m$ arcs admits a partition $(X,Y)$ of its vertex-set such that
\[
    e_D(X,Y) \geq \tfrac{1}{4}m + \tfrac{1}{16}(\sqrt{8m+1}-1).
\]
It turns out that this straightforward bound is tight for infinitely many values of $m$, even in the restricted case of {\it tournaments}, which are orientations of complete graphs, as shown by Bollob\'as and Scott~\cite[Lemma~28]{bollobasCC10}.

Motivated by the above, Scott~\cite{scottBOOK2005} initiated the study of cuts with many arcs in {\it both} directions, and posed the following well-known judicious partitioning problem for directed graphs. Given a digraph $D$ and a set $X$ of vertices, let 
\[
    \minedges_D(X) = \min \Big\{e_D\big(X,V(D)\setminus X\big), e_D\big(V(D)\setminus X,X\big)\Big\}.
\]
An {\it out-neighbour} of a vertex $v$ in $D$ is a vertex $u$ such that $vu$ is an arc of $D$. The set of out-neighbours of $v$ is denoted by $N^+_D(v)$. We define the {\it out-degree} of $v$ as $d^+_D(v) = |N^+_D(v)|$. Similarly, an {\it in-neighbour} of $v$ is a vertex $u$ such that $uv \in A(D)$, the set of in-neighbours of $v$ is denoted by $N^-_D(v)$, and its {\it in-degree} is $d^-_D(v) = |N^-_D(v)|$. When $D$ is clear from the context, we omit the subscripts in the notation above.

\begin{problem*}[Scott~\cite{scottBOOK2005}]
    For every integer $\delta\geq 1$, what is the largest constant $c_\delta\geq0$ such that every digraph $D$ with $m$ arcs and minimum out-degree at least $\delta$ admits $X\subseteq V(D)$ with $\minedges_D(X)\geq (c_\delta -o(1)) \cdot m$?
\end{problem*}

Scott's problem has attracted a lot of attention within the last decade, and many works have been devoted to proving partial or analogous results. 
While $c_1=0$ is trivial, in a seminal paper, 
Lee, Loh, and Sudakov ~\cite{leeRSA48} proved that $c_2=\frac{1}{6}$, $c_3=\frac{1}{5}$, conjectured that $c_\delta= \frac{1}{4}-\frac{1}{8\delta-4}$, and proved that, if true, this would be tight.
Going one step further, Liu and Yu~\cite{liuJGT98} confirmed the conjecture for $\delta=4$.
Folz and Tyomkyn~\cite{folzArxiv26} recently announced an AI-assisted proof of the conjecture, thereby improving on numerous intermediate results~\cite{houSCM63, houJCTB132, wuDM345}, see also~\cite{houEJC84,liuRSA64}.

\subsection{Bisections of digraphs}

Motivated by Scott's problem as well as the result of Lee, Loh, and Sudakov~\cite{leeJCTB103} for bisections of undirected graphs, people also looked at bisections of digraphs. Similarly to graphs, a {\it bisection} of a digraph is a partition $(X,Y)$ of its vertex-set such that $|X|$ and $|Y|$ differ by at most $1$. In this context, Hou, Wu, and Yan~\cite{houEJC63} proved that, for every even integer $\delta\geq 2$,  every digraph $D$ with $m$ arcs and minimum out-degree at least $\delta$ admits a bisection $(X,Y)$ such that
$
    \minedges_D(X)\geq\left(\tfrac{1}{4} -\tfrac{1}{4\delta+4} -o(1) \right)m
$.
They further showed that this is tight up to the $o(1)$ term, 
hence solving the analogue of Scott's problem for bisections, see also~\cite{liuRSA64,maarXiv26}.
In the same paper, Hou, Wu, and Yan~\cite{houEJC63} gave sufficient conditions to guarantee that a digraph~$D$ admits a bisection $(X,Y)$ of $D$ with
\begin{equation}
    \label{eq:lowerbound_minedges}
    \minedges_D(X)\geq\left(\tfrac{1}{4} -\epsilon \right)m
\end{equation}
for some $\epsilon >0$. 
Weaker conditions have been obtained recently in~\cite{maUnpublished}. In particular,~\eqref{eq:lowerbound_minedges} holds when $m \geq n/2\epsilon$, where $n$ is the number of vertices of $D$ (see~\cite[Theorem~1.4]{maUnpublished}).

\subsection{Maximum cuts of tournaments}

This paper is devoted to maximum cuts and bisections of {\it tournaments}, which is the class of orientations of complete graphs. The structure of tournaments is rather rich, as shown for instance by the results in~\cite{moon1968topics,APSComb21,NSSJCTB173}.
Surprisingly, despite a growing interest for maximum cut problems in digraphs, we are not aware of any work related to Edwards-type bounds for tournaments. The goal of the paper is to fill this gap. Since every tournament on $n$ vertices has precisely $\binom{n}{2}$ arcs, we state our bounds in terms of $n$ only.

We first wish to mention that, when only one direction of the cut is of interest, the question is rather straightforward. In particular, the arguments given by Bollob\'as and Scott in~\cite[Section~9]{bollobasCC10} show that every tournament $T$ on $n$ vertices admits a bisection $(X,Y)$ with
\[
    e_T(X,Y) \geq 
    \begin{cases}
        \tfrac{1}{8}n^2 - \tfrac{1}{8} &\text{if $n$ is odd,}\\
        \tfrac{1}{8}n^2 + \tfrac{1}{4}n &\text{if $n$ is even.}
    \end{cases}
\]
Both bounds are best possible, even if the partition $(X,Y)$ is not required to be a bisection. We thus only consider cuts with many arcs in both directions. 

Let $T=(V,A)$ be a tournament of order $n$. 
We let $\dicut(T)$ denote the largest $c\in \mathbb{N}$ such that $V$ admits a partition $(X,Y)$ with at least $c$ arcs in both directions between $X$ and $Y$, that~is, 
\[
    \dicut(T) = \max \big\{ \minedges_T(X) : X\subseteq V(T)\big\}.
\]
We also consider the case of bisections, for which we define
\[
    \dicutbis(T) = \max \big\{ \minedges_T(X) : X\subseteq V(T) \text{~and~} |X| = \lfloor n/2\rfloor \big\}.
\]
Observe that, by definition, $\dicut(T) \geq \dicutbis(T)$. 
A naive way to obtain a lower bound on $\dicutbis(T)$ and $\dicut(T)$ is to arbitrarily pair the vertices of $T$ and then separate each pair independently and uniformly at random (and, if $n$ is odd, then put the last vertex arbitrarily on one side of the partition). Standard concentration bounds then imply that, with positive probability, the obtained bisection $(X,Y)$ satisfies
\[
    \minedges_T(X) \geq \tfrac{1}{8}n^2 - O(n\sqrt{n}).
\]
In the more careful case consisting of pairing vertices with closer out-degrees (that is, ordering the vertices $v_1,v_2,\ldots,v_n$ such that $d^+(v_1) \leq d^+(v_2) \leq \ldots \leq d^+(v_n)$ and pairing $v_{2i-1}$ with $v_{2i}$ for every $1\leq i \leq n/2$), the same strategy yields a bisection $(X,Y)$ satisfying
\[
    \minedges_T(X) \geq \tfrac{1}{8}n^2 - O(n)
\]
with positive probability. Finally, we note that~\eqref{eq:lowerbound_minedges} holds for $\epsilon = \frac{1}{n-1}$ by~\cite[Theorem~1.4]{maUnpublished}, which already implies that $T$ admits a bisection $(X,Y)$ with
\[
    \minedges_T(X) \geq \tfrac{1}{8}n^2 - \tfrac{5}{8}n.
\]
We prove the following stronger lower bound. 

\begin{theorem}
\label{thm:general_lower_bound}
Every tournament $T$ of order $n$ satisfies 
\[
\dicut(T) \geq \dicutbis(T) \geq 
\begin{cases}
    \tfrac{1}{8}n^2-\tfrac{1}{4}n-\tfrac{1}{8} &\text{if $n$ is odd,}\\
    \tfrac{1}{8}n^2-\tfrac{1}{4}n &\text{if $n$ is even.}
\end{cases}
\]
\end{theorem}

We actually obtain more precise bounds in terms of the out-degree sequence of the tournament $T$, see~\Cref{thm:general_lower_bound_precise} below. 
When $n$ is even, the bound of \Cref{thm:general_lower_bound} is best possible. Indeed, we show that for every even integer $n\in \mathbb{N}$, there exists a tournament $T$ of order $n$ such that $\dicut(T)= \tfrac{1}{8}n^2-\tfrac{1}{4}n$, see Proposition~\ref{prop:construction_even} below.
However, the situation is different when $n$ is odd, as we show that the bound of Theorem~\ref{thm:general_lower_bound} can be strengthened by an additive term of order $\Omega(\sqrt{n})$.

\begin{restatable}{theorem}{lowerboundoddbisection}
    \label{thm:bound_odd}
    Every tournament $T$ of odd order $n$ satisfies $\dicutbis(T) \geq \tfrac{1}{8}n^2 - \tfrac{1}{4}n + \tfrac{1}{2}{\sqrt{n}}-3$.
\end{restatable}

The bound of \Cref{thm:bound_odd} is tight up to an additive $O(n^{1/4})$ term. Moreover, for infinitely many values of $n$, it differs from the optimal by less than~$3$.

\begin{restatable}{theorem}{thmconstructionodd}
    \label{thm:construction_odd}
    For every odd integer $n\in \mathbb{N}$, there exists a tournament $T$ of order $n$ such that 
    \[
    \dicutbis(T)\leq \tfrac{1}{8}n^2 - \tfrac{1}{4}n + \tfrac{1}{2}\sqrt{n} + 2 n^{1/4} + \tfrac{9}{4}.
    \]
    Moreover, for infinitely many odd integers $n$, $\dicutbis(T)\leq \tfrac{1}{8}n^2 - \tfrac{1}{4}n + \tfrac{1}{2}\sqrt{n}- \tfrac{3}{8}$.
\end{restatable}

The situation is again different when considering partitions instead of bisections, as in this case the bound of Theorem~\ref{thm:general_lower_bound} can be strengthened by an additive term of order $\Omega(n^{2/3})$.

\begin{restatable}{theorem}{lowerboundpartitionodd}
    \label{thm:lowerbound_odd_partition}
    Every tournament $T$ of odd order $n$ satisfies 
    $\dicut(T) \geq \tfrac{1}{8}n^2 - \tfrac{1}{4}n +\tfrac{3}{8}n^{2/3} - O(n^{1/3})$.
\end{restatable}

\Cref{thm:lowerbound_odd_partition} is tight up to the $O(n^{1/3})$ term.

\begin{restatable}{theorem}{constructionoddpartition}
    \label{thm:construction_odd_partition}
    For every odd integer $n\in \mathbb{N}$, there exists a tournament $T$ of order $n$ such that 
    \[
    \dicut(T)\leq \tfrac{1}{8}n^2 - \tfrac{1}{4}n + \tfrac{3}{8} n^{2/3} + O(n^{1/3}).
    \]
\end{restatable}

Our results are summarised in Table~\ref{table:results}. For a positive integer $n$, we denote by $\dicut(n)$ and $\dicutbis(n)$ the minimum, taken over all tournaments $T$ of order $n$, of respectively $\dicut(T)$ and $\dicutbis(T)$.

\begin{table}[H]
\centering
\setlength{\tabcolsep}{12pt}
\begin{tabular}{|Sc|Sc|Sc|}
\cline{2-3}
\multicolumn{1}{c|}{} & $n$ even & $n$ odd \\ \hline
$\dicutbis(n)$
    & $\tfrac{1}{8}n^2-\tfrac{1}{4}n$
    & $\tfrac{1}{8}n^2-\tfrac{1}{4}n + \tfrac{1}{2}\sqrt{n}+ O(n^{1/4})$ \\ \hline
$\dicut(n)$
    & $\tfrac{1}{8}n^2-\tfrac{1}{4}n$
    & $\tfrac{1}{8}n^2 - \tfrac{1}{4}n + \frac{3}{8}n^{2/3} + O(n^{1/3})$ \\ \hline
\end{tabular}
\caption{The asymptotic values of $\dicutbis(n)$ and $\dicut(n)$.}
\label{table:results}
\end{table}

We conclude this section with the following open problem.
While Theorem~\ref{thm:bound_odd} is tight up to an additive constant for infinitely many values of $n$, we suspect that a result analogous to the one of Alon~\cite{alonComb16} for graphs holds. 

\begin{problem}
    Show that $\limsup_{n \to \infty} \big(\dicutbis(n) - (\tfrac{1}{8}n^2 - \tfrac{1}{4}n +\tfrac{1}{2}\sqrt{n})\big) = +\infty$.
\end{problem}

We are inclined to believe that $\big(\dicutbis(n) - (\tfrac{1}{8}n^2 - \tfrac{1}{4}n +\tfrac{1}{2}\sqrt{n})\big) \in \Omega(n^{1/4})$ for infinitely many odd integers $n$.
It would also be interesting to tighten the fourth-order term for $\dicut(n)$.

\subsection{Organisation of the paper.}

The remainder of the paper is devoted to the proofs of the results. We first provide specific notation, basic properties, and well-known results used later on in Section~\ref{sec:preliminaries}.
In Section~\ref{sec:constructions}, we give constructions of tournaments $T$ for which $\dicut(T)$ or $\dicutbis(T)$ is significantly smaller than $\tfrac{1}{8}n^2$, hence showing \Cref{thm:construction_odd,thm:construction_odd_partition} as well as the tightness of Theorem~\ref{thm:general_lower_bound} in the even case (\Cref{prop:construction_even}).
Theorems~\ref{thm:general_lower_bound},~\ref{thm:bound_odd}, and~\ref{thm:lowerbound_odd_partition} are shown in Sections~\ref{sec:general_lower_bound},~\ref{sec:bound_odd}, and~\ref{sec:lowerbound_odd_partition}, respectively.

\section{Preliminaries}
\label{sec:preliminaries}

In this section, we provide some notation and easy properties of tournaments used later on.
Given $k\in \mathbb{N}$, we denote by $[k]$ the set of integers $\{1,\dots,k\}$, with the convention $[0] = \emptyset$. Parts of a partition are always allowed to be empty.

\begin{proposition}[{\cite[Proposition~2.2.1]{bang2018}}]
    \label{prop:mindegree_half}
    Every tournament on $n$ vertices admits a vertex with in-degree at least $\frac{n-1}{2}$. 
\end{proposition}
\begin{proposition}[{\cite[Proposition~2.2.2]{bang2018}}]
    \label{prop:number_vertices_smalldegree}
    Let $k\in \mathbb{R}_{\geq 0}$. Every tournament $T$ has at most $2k+1$ vertices of out-degree (respectively, in-degree) at most $k$. 
\end{proposition}

Let $T$ be a tournament with vertex-set $\{v_1,\dots,v_n\}$, where $d^+(v_1)\leq d^+(v_2) \leq \ldots\leq d^+(v_n)$.
We define 
\[
\rho(T) = \max_{1\leq i\leq n-1} \big(d^+(v_{i+1}) - d^+(v_{i})\big)
\qquad
\text{and}
\qquad
\rhoe(T) = \max_{1\leq i \leq \lfloor n/2\rfloor} \big(d^+(v_{2i}) - d^+(v_{2i-1})\big),
\]
with the convention $\rho(T)=\rhoe(T) = 0$ if $n\leq 1$. We have the following general bound.

\begin{proposition}
    \label{prop:upper_bound_rho}
    Every tournament $T$ of order $n$ satisfies $\rhoe(T) \leq \rho(T) \leq n/2$.
\end{proposition}
\begin{proof}
    By definition, we clearly have $\rhoe(T) \leq \rho(T)$. 
    Assume for a contradiction that $\rho(T) > n/2$. Therefore, by definition of $\rho$, there exists an integer $i\in [0,n-1]$ such that all vertices in $T$ have out-degree either at most $i$ or at least $i +\lfloor \tfrac{n}{2}\rfloor +1$.
    Hence, $V(T)$ admits a partition $(X,Y)$ where $d^+(x) \leq i$ for every $x\in X$ and
    $d^-(y) \leq n-1 - (i +\lfloor \tfrac{n}{2}\rfloor +1) = \lceil \tfrac{n}{2}\rceil -i -2$
    for every $y\in Y$.
    By Proposition~\ref{prop:number_vertices_smalldegree},
    $n=|X| + |Y| \leq (2i+1) + 2(\lceil \tfrac{n}{2}\rceil -i -2) + 1 \leq n-1$,
    a contradiction.
\end{proof}

For every tournament $T$ and every set $X\subseteq V(T)$, we let 
\[
\diff_T(X) = e_T(X,V(T)\setminus X) - e_T(V(T)\setminus X,X). 
\]

\begin{proposition}
    \label{prop:formula_diff_X}
    For every tournament $T$ of order $n$ and every partition $(X,Y)$ of $V(T)$,
    \[
        \diff_T(X) = 2\sum_{x\in X} (d^+(x)-\tfrac{1}{2}(n-1)) = 2\sum_{y\in Y} (d^-(y) - \tfrac{1}{2}(n-1)).
    \]
\end{proposition}
\begin{proof}
    Observe that 
    $\sum_{x\in X}d^+(x) = \binom{|X|}{2} + e_{T}(X, Y)$, and
    $\sum_{x\in X}d^-(x) = \binom{|X|}{2} + e_{T}(Y, X)$.
    Therefore, subtracting these two equalities  yields
    \begin{align*}
        \diff_T(X) &= e_T(X,Y) - e_T(Y,X)\\
        &= \sum_{x\in X} (d^+(x) - d^-(x)) = \sum_{x\in X} (d^+(x) - (n-1-d^+(x)))= 2\sum_{x\in X} (d^+(x) - \tfrac{1}{2}(n-1)),
    \end{align*}
    showing the first equality of the statement. The second one can be shown similarly.
\end{proof}

Recall that, given a tournament $T$ and a partition $(X,Y)$ of $V(T)$, we have
$\minedges_T(X) =\min(e_T(X,Y), e_T(Y,X)).$
We note that $\minedges_T(X)$ and $\diff_T(X)$ are related as follows.

\begin{proposition}
    \label{prop:relation_d_and_diff}
    For every tournament $T$ and partition $(X,Y)$ of $V(T)$, we have
    \[
        2 \cdot \minedges_T(X) = |X|\cdot |Y| -|\diff_T(X)|.
    \]
\end{proposition}
\begin{proof}
    Note that $e_T(X,Y) + e_T(Y,X) = |X|\cdot |Y|$. Hence,
    \begin{align*}
        2\cdot \minedges_T(X)&= 2\cdot \min \big\{e_T(X,Y), e_T(Y,X) \big\}\\
        &= \Big(\max \big\{e_T(X,Y), e_T(Y,X) \big\} + \min \big\{e_T(X,Y), e_T(Y,X) \big\}\Big)\\
        &\quad - \Big(\max \big\{e_T(X,Y), e_T(Y,X) \big\} - \min \big\{e_T(X,Y), e_T(Y,X) \big\}\Big)\\
        &= |X|\cdot |Y| -  |\diff_T(X)|. \qedhere
    \end{align*}
\end{proof}

Finally, we use the following easy observation many times.

\begin{lemma}
    \label{lem:reconfiguration_lemma}
    Let $c,\ell\in \mathbb{R}$, let $T$ be a tournament, and let $X_1,\dots, X_t \subseteq V(T)$ be a non-empty sequence such that:
    \begin{enumerate}[label=(\roman*)]
        \item $\diff_T(X_1) \leq \ell +c$;
        \label{enum:reconfiguration_lemma:1}
        \item $\diff_T(X_t) \geq \ell-c$; and
        \label{enum:reconfiguration_lemma:2}
        \item for every $i\in [t-1]$, $|\diff_T(X_i) - \diff_T(X_{i+1})|\leq 2c$.
        \label{enum:reconfiguration_lemma:3}
    \end{enumerate}
    Then, there exists $i\in [t]$ such that 
    $|\diff_T(X_i) - \ell | \leq c$.
\end{lemma}
\begin{proof}
    By~\ref{enum:reconfiguration_lemma:1}, the statement holds for $i=1$ if $\diff_T(X_1) \geq \ell-c$, so let us assume that $\diff_T(X_1)< \ell-c$. Let thus $j\in [t]$ be the largest index such that $\diff_T(X_j) < \ell-c$, and observe that $j\leq t-1$ by~\ref{enum:reconfiguration_lemma:2}.
    Hence, by choice of $j$ and by~\ref{enum:reconfiguration_lemma:3}, we have
    \[
        \ell-c\leq \diff_T(X_{j+1}) \leq \diff_T(X_j) + 2c < \ell+c,
    \]
    so the result holds for $i=j+1$.
\end{proof}

\section{Constructions}
\label{sec:constructions}

In this section we provide constructions of tournaments $T$ on $n$ vertices with $\dicut(T)$ or $\dicutbis(T)$ being significantly smaller than $\tfrac{1}{8}n^2$.

\subsection{Tournaments of even order}

We start with the case of tournaments of even order.
As claimed in the introduction, the following shows that the bound of Theorem~\ref{thm:general_lower_bound} is optimal.

\begin{proposition}
    \label{prop:construction_even}
    For every even integer $n\in \mathbb{N}$, there exists a tournament $T$ of order $n$ such that
    $\dicut(T) \leq \tfrac{1}{8}n^2 - \tfrac{1}{4}n$.
\end{proposition}

\begin{proof}
    The statement being trivial for $n=0$, let us assume $n=2k\geq 2$.
    Let $R$ be an arbitrary regular tournament on $2k-1$ vertices, that is, $d_R^+(u)=k-1$ for every $u\in V(R)$. The existence of such tournaments is well-known, see for instance~\cite[Section~2.1]{bang2018}.
    Let then $T$ be the tournament obtained from $R$ by adding a new vertex $v$ dominating $R$, that is such that $N^+_T(v) = V(R)$.

    Let us show that $\dicut(T) \leq \tfrac{1}{8}n^2 - \tfrac{1}{4}n$ by considering an arbitrary partition $(X,Y)$ of $V(T)$. By symmetry, assume that
    $v\in X$, and let $X'=X\setminus \{v\}$. Since $R$ is regular, it is well-known that every partition $(U,W)$ of $V(R)$ satisfies 
    \[
    e_R(U,W) = e_R(W,U) = \tfrac{1}{2} |U|\cdot |W|,
    \]
    see for instance~\cite[Lemma~5.3.6]{bang2018}. Therefore, since $v\in X$ and $v$ dominates $V(R)$, we have
    \[
        e_T(Y,X) =  e_R(Y,X') = \tfrac{1}{2} |Y|\cdot |X'|.
    \]
    Since $|Y|+|X'| = 2k-1$, it follows that
    \[
        e_T(Y,X) = \tfrac{1}{2} |Y|\cdot |X'| \leq  \tfrac{1}{2}k(k-1) = \tfrac{1}{8}n^2 - \tfrac{1}{4}n.
    \]
    Since $(X,Y)$ is arbitrary, the statement follows.
\end{proof}

\subsection{Tournaments of odd order}

In order to avoid duplicating arguments for the cases of bisections and partitions, in this section we define a general tournament $\Tcal(s,t,\ell)$ for three non-negative integers $s$, $t$, and $\ell$, with the following properties.

\begin{lemma}
    \label{lemma:construction_T(s,t,ell)}
    For every $s,t,\ell \in \mathbb{N}$, there exists a tournament $\Tcal(s,t,\ell)$ of odd order $n=2k+1$, with a vertex-partition $(V_1,V_2,V_3)$, such that:
    \begin{enumerate}[label=(\roman*)]
        \item $k = 2st+s+t+\ell $;
        \item vertices in $V_1$ have out-degree $s+t$;
        \item vertices in $V_2$ have out-degree $k+s$; 
        \item vertices in $V_3$ have out-degree $k+s+1$; and
        \item $|V_3| = \ell$.
        \label{enum:construction_T(s,t,ell)}
    \end{enumerate}
\end{lemma}
\begin{proof}
    We provide an explicit construction of $\Tcal(s,t,\ell)$, see Figure~\ref{fig:construction} for an illustration.
    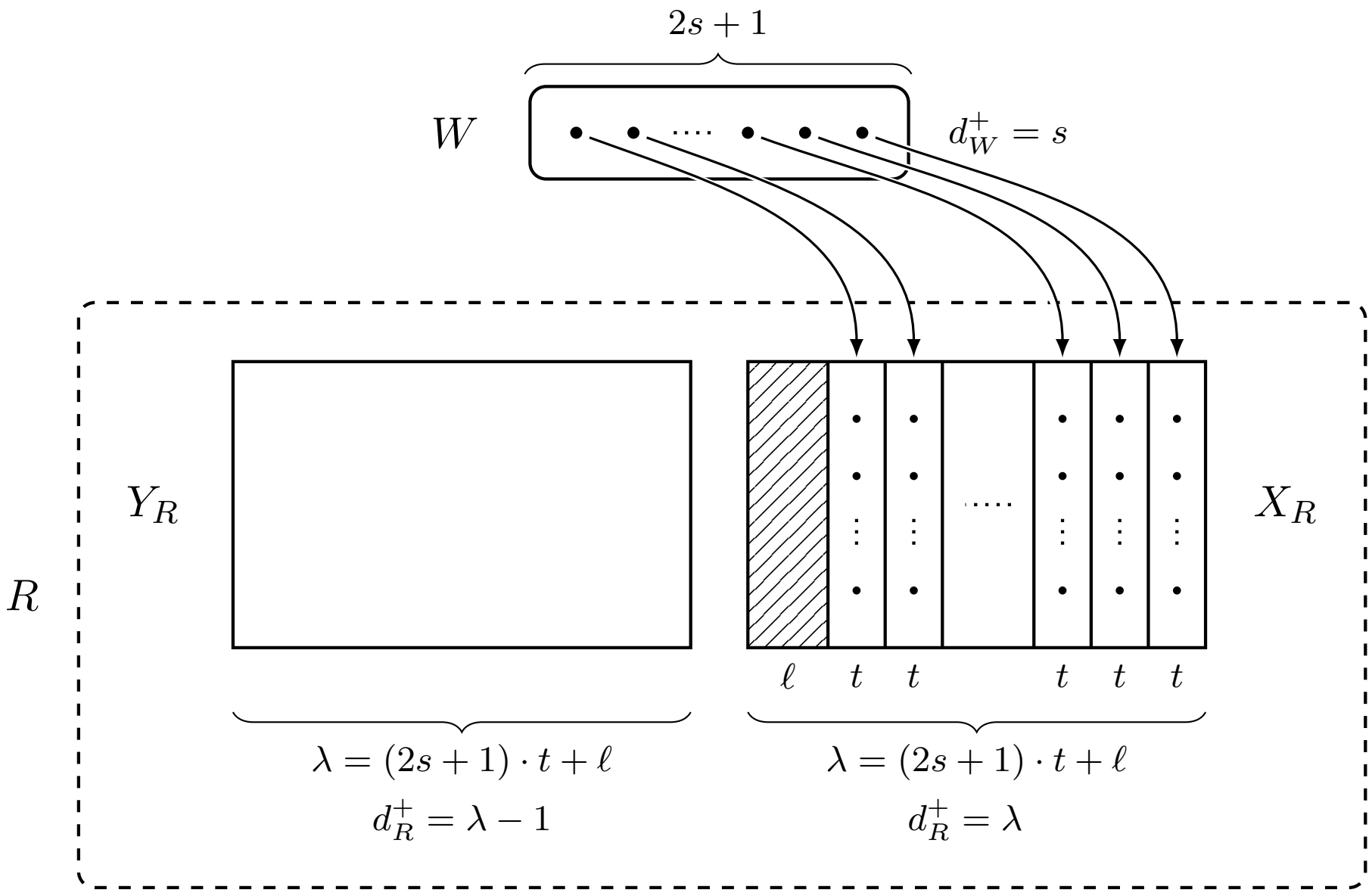
\begin{figure}
    \centering
    \begin{tikzpicture}[Xset/.style={rounded corners, draw=black, inner sep=8pt}]
    \begin{scope}[rotate=-90]
    \foreach \i in {0,1,2,4,5}{
        \node[svertex] (w\i) at (1,-\i*0.5) {};
    }
    \draw[dotted, thick] (1,-2.65*0.5) -- (1,-3.35*0.5);

    \newcommand{\widthR}{2.5} 
    \newcommand{\colorR}{black} 

        \begin{scope}[xshift=3cm, yshift=2cm]
        \draw[\colorR, thick] (0,1) rectangle (\widthR,-3);
        \draw[\colorR, thick] (0,0.5) -- (\widthR,0.5);
        \draw[\colorR, thick] (0,0) -- (\widthR,0);
        \draw[\colorR, thick] (0,-0.5) -- (\widthR,-0.5);
        \draw[\colorR, dotted, thick] (\widthR/2,-0.7) -- (\widthR/2,-1.1);
        \draw[\colorR, thick] (0,-1.3) -- (\widthR,-1.3);
        \draw[\colorR, thick] (0,-1.8) -- (\widthR,-1.8);
        \draw[\colorR, thick] (0,-2.3) -- (\widthR,-2.3);
        \fill[
            pattern={Lines[angle=45, distance=3pt, line width=0.3pt]},
            pattern color=black
        ] (0,-2.3) rectangle (\widthR,-3);

        \node (root) at (-0.1,0.75) {};

        \foreach \i in {0,1,2}{
            \node[outer sep=0pt, inner sep=1pt] (r\i) at (0,0.75-\i*0.5) {};
            \node[vsvertex] at (0.2*\widthR,0.75-\i*0.5) {};
            \node[vsvertex] at (0.4*\widthR,0.75-\i*0.5) {};
            \draw[\colorR, dotted, thick] (0.55*\widthR,0.75-\i*0.5) -- (0.65*\widthR,0.75-\i*0.5);
            \node[vsvertex] at (0.8*\widthR,0.75-\i*0.5) {};
            \node[] at (1.1*\widthR,0.75-\i*0.5) {\footnotesize $t$};
        }
        \foreach \i in {4,5}{
            \node[outer sep=0pt, inner sep=1pt] (r\i) at (0,0.45-\i*0.5) {};
            \node[vsvertex] at (0.2*\widthR,0.45-\i*0.5) {};
            \node[vsvertex] at (0.4*\widthR,0.45-\i*0.5) {};
            \draw[\colorR, dotted, thick] (0.55*\widthR,0.45-\i*0.5) -- (0.65*\widthR,0.45-\i*0.5);
            \node[vsvertex] at (0.8*\widthR,0.45-\i*0.5) {};
            \node[] at (1.1*\widthR,0.45-\i*0.5) {\footnotesize $t$};
        }
        \node[] at (1.1*\widthR,-2.65) {\footnotesize $\ell$};
    \end{scope}

    \begin{scope}[xshift=3cm, yshift=-2.5cm]
        \draw [\colorR, thick] (0,1) rectangle (\widthR,-3);
    \end{scope}
    \end{scope}
    \node[Xset, fit=(w0)(w5), line width=2.4pt, white] {};
    \node[Xset, fit=(w0)(w5), line width=0.8pt, label={[label distance=0.3cm]left:$W$}, label={[label distance=0.2cm]right:{\footnotesize $d^+_W=s$}}] {};
    \draw [decorate,decoration={brace,amplitude=5pt,raise=4ex}] (-2.95,-1.15) -- (0.43,-1.15) node[midway, yshift=1.1cm]{{\footnotesize $2s+1$}};

    \draw [decorate,decoration={brace,amplitude=5pt,raise=4ex, mirror}] (-1,-5.4) -- (3,-5.4) node[midway, yshift=-1.1cm]{{\footnotesize $\lambda = (2s+1) \cdot t + \ell$}};
    \node at (0.9,-7) {{\footnotesize $d^+_R = \lambda$}};

    \draw [decorate,decoration={brace,amplitude=5pt,raise=4ex, mirror}] (-5.5,-5.4) -- (-1.5,-5.4) node[midway, yshift=-1.1cm]{{\footnotesize $\lambda = (2s+1) \cdot t + \ell$}};
    \node (dpRlambdam1) at (-3.5,-7) {{\footnotesize $d^+_R = \lambda-1$}};

    \node[] (XR) at (-6.2,-4.25) {$Y_R$};
    \node[] (YR) at (3.7,-4.25) {$X_R$};

    \node[Xset, fit=(dpRlambdam1)(XR)(YR)(root), line width=2.8pt, white] {};
    \node[Xset, fit=(dpRlambdam1)(XR)(YR)(root), line width=0.8pt, label={[label distance=0.2cm]left:$R$}, dashed] {};
    \foreach \i in {0,1,2,4,5}{
        \draw[line width=1.6pt, white] (w\i) to[out=-20,in=90] (r\i);
        \draw[tarc, line width=0.6pt] (w\i) to[out=-20,in=90] (r\i);
    }
    \end{tikzpicture}
    \caption{An illustration of the construction of $\Tcal(s,t,\ell)$. The hatched vertices correspond to $X_R^0$. In $\Tcal(s,t,\ell)$, the vertices of $W$ have out-degree $s+t$, the vertices of $X_R^0$ have out-degree $k+s+1$, and all other vertices have out-degree $k+s$. }
    \label{fig:construction}
    \end{figure}
    
    Let $\lambda = (2s+1)\cdot t +\ell$, and let $R$ be a tournament on $2\lambda$ vertices such that, for some bisection $(X_R,Y_R)$ of $R$,  all vertices in $X_R$ have out-degree $\lambda$ in $R$, and all vertices in $Y_R$ have out-degree $\lambda-1$ in $R$. Such a tournament can be obtained from a regular tournament on $2\lambda+1$ vertices by removing an arbitrary vertex.
    We then add to $R$ a disjoint regular tournament $W$ on $2s+1$ vertices $w_1,\dots,w_{2s+1}$.

    We now describe the orientations of the arcs between $V(W)$ and $V(R)$.
    We arbitrarily partition $X_R$ into $2s+2$ parts $(X_R^0,X_R^1,\dots,X_R^{2s+1})$ where $|X_R^0| = \ell$ and $|X_R^i| = t$ for every $i\in [2s+1]$, which is possible by choice of $\lambda$. Next, for every $i\in [2s+1]$, we add all the arcs from $w_i$ to $X_R^i$. All the other arcs between $R$ and $W$ go from $V(R)$ to $V(W)$. This completes the description of $\Tcal(s,t,\ell)$. 

    Let $n=2k+1=|V(\Tcal(s,t,\ell))|$. By construction, $n= |R| +|W| = 2\lambda +2s+1 = 4st+2(s+t)+2\ell+1$, and $k=2st+s+t+\ell$. Let $V_1 = V(W)$, $V_3 = X_R^0$, and $V_2 = V(R) \setminus V_3$. By construction, $(V_1,V_2,V_3)$ is a partition of $V(\Tcal(s,t,\ell))$. Moreover, it is straightforward to check that
    \begin{itemize}
        \item vertices in $V_1$ have out-degree $s+t$,
        \item vertices in $V_2$ have out-degree $\lambda + 2s = k+s$, and
        \item vertices in $V_3$ have out-degree $k+s+1$ and $|V_3| = \ell$. \qedhere
    \end{itemize}
\end{proof}

From now on, for every three integers $s,t,\ell\in \mathbb{N}$, we fix an arbitrary tournament $\Tcal(s,t,\ell)$ satisfying the statement of Lemma~\ref{lemma:construction_T(s,t,ell)}, and denote by $f(s,t,\ell)$ its order, so
\[
    f(s,t,\ell) = 4st+2(s+t) + 2\ell +1.
\]
The key lemma of our construction is the following. 
In the next subsections, we will derive the results by simply seeing how some odd integer $n\in \mathbb{N}$ can be written as $n=f(s,t,\ell)$ for well-chosen parameters $s,t,\ell$.

\begin{lemma}
    \label{lemma:general_construction}
    Let $s,t,\ell \in \mathbb{N}$ and $n=f(s,t,\ell)$. The tournament $T=\Tcal(s,t,\ell)$ satisfies
    \begin{enumerate}[label=(\roman*)]
        \item $\dicutbis(T) \leq \tfrac{1}{8}n^2 - \tfrac{1}{4}n + \tfrac{1}{2}(s+t+\ell) + \tfrac{1}{8}$; and
        \label{enum:general_construction:1}
        \item $\dicut(T) \leq \tfrac{1}{8}n^2 - \tfrac{1}{4}n + \tfrac{1}{2}(s^2+t+\ell) + \tfrac{1}{8}$.
        \label{enum:general_construction:2}
    \end{enumerate}
\end{lemma}
\begin{proof}
    Let $k=\frac{n-1}{2}$.
    We first show that, for any subset $X\subseteq V(T)$, $|\diff_T(X)|$ is large. Since $X$ is arbitrary, it will then follow from \Cref{prop:relation_d_and_diff} that $\dicutbis(T)$ and $\dicut(T)$ are small.

    \begin{claim}
        \label{claim:construction_largediff}
        Let $X\subseteq V(T)$ and $h\in \mathbb{N}$ be such that $|X| = k-h$. Then $\frac{1}{2}|\diff_T(X)| \geq st - sh$.
    \end{claim}
    \begin{proofclaim}
        By definition of $T$, there exists a partition $(V_1,V_2,V_3)$ of $V(T)$ such that vertices in $V_1$ have out-degree $s+t$, vertices in $V_2$ have out-degree $k+s$, vertices in $V_3$ have out-degree $k+s+1$, and $|V_3|=\ell$.
        Let $i,j$ be such that $|X\cap V_1| = i$ and $|X\cap V_3|=j$. Then, since $|X| = k-h$, by \Cref{prop:formula_diff_X} we have
        \begin{align*}
            \tfrac{1}{2}\diff_T(X) = \sum_{x\in X} (d^+(x) - k) &= (s+t-k)\cdot i + s\cdot (k-h-i-j) + (s+1) \cdot j\\
            &= (t-k)\cdot i+sk -sh +j.
        \end{align*}
        Observe that $k$ is at least $t$, so the function $i\mapsto (t-k)\cdot i+sk -sh +j$ is non-increasing in $i$. Hence, if $i\leq s$ we have
        \[
             \tfrac{1}{2}\diff_T(X) \geq st-sh+j \geq st-sh,
        \]
        and if $i\geq s+1$ then 
        \[
             \tfrac{1}{2}\diff_T(X) \leq st-sh+j + t-k = -st-s+(j-\ell) -sh \leq -st-s-sh,
        \]
        where in the last inequality we use that $j\leq |V_3| = \ell$ by definition of $j$.
        In both cases, we conclude that $\tfrac{1}{2}|\diff_T(X)| \geq  st-sh$, as desired.
    \end{proofclaim}

    Let now $(X,Y)$ be an arbitrary partition of $V(T)$. By symmetry of $X$ and $Y$, we assume without loss of generality that $|X|\leq k$, and we let $h\in \mathbb{N}$ such that $|X| = k-h$. By \Cref{prop:relation_d_and_diff} and Claim~\ref{claim:construction_largediff}, and using the fact that $2st = k-s-t-\ell$, we have
    \begin{align*}
        \minedges_T(X) &\leq \tfrac{1}{2}(k-h)(k+h+1) -st + sh\\
        &= \tfrac{1}{2}k^2 - \tfrac{1}{2}h(h+1) + sh + \tfrac{1}{2}(s+t+\ell).
    \end{align*}
    Since $k=\frac{n-1}{2}$, it follows that 
    \begin{equation}
        \minedges_T(X) \leq \tfrac{1}{8}n^2 - \tfrac{1}{4}n - \tfrac{1}{2}h(h+1) + sh +  \tfrac{1}{2}(s+t+\ell) + \tfrac{1}{8}.
        \label{eq:upper_bound_CTX_stl}
    \end{equation}
    Recall that this holds for an arbitrary partition $(X,Y)$ with $|X|\leq |Y|$. Since, by definition, $\minedges_T(X) = \minedges_T(Y)$ for every vertex-partition $(X,Y)$, \eqref{eq:upper_bound_CTX_stl} actually holds for every partition $(X,Y)$.  If $(X,Y)$ is a bisection, we have $h=0$, which shows that
    \[
        \dicutbis(T) \leq \tfrac{1}{8}n^2 - \tfrac{1}{4}n + \tfrac{1}{2}(s+t+\ell) + \tfrac{1}{8},
    \]    
    implying~\ref{enum:general_construction:1}.
    For~\ref{enum:general_construction:2}, observe that the function $h\mapsto -\tfrac{1}{2}h(h+1) + sh$ on $\mathbb{Z}$ is maximised for $h\in \{s-1,s\}$. Therefore, by~\eqref{eq:upper_bound_CTX_stl}, we have
    \[
        \dicut(T) \leq \tfrac{1}{8}n^2 - \tfrac{1}{4}n +   \tfrac{1}{2}(s^2+t+\ell) + \tfrac{1}{8}. \qedhere
    \]
\end{proof}

\subsection{Odd bisections}

We now prove Theorem~\ref{thm:construction_odd}, which we first recall here for convenience.

\thmconstructionodd*

\begin{proof}
    We first prove the second part of the statement. For an arbitrarily large integer $s$, let us fix $T = \Tcal(s,s,0)$. Observe that $T$ has $n=f(s,s,0)=(2s+1)^2$ vertices, and by \Cref{lemma:general_construction}\ref{enum:general_construction:1}, 
    \[
        \dicutbis(T) \leq \tfrac{1}{8}n^2 - \tfrac{1}{4}n + s + \tfrac{1}{8}.
    \]
    Since $s=\frac{1}{2}\sqrt{n}-\tfrac{1}{2}$, this implies $\dicutbis(T) \leq \tfrac{1}{8}n^2 - \tfrac{1}{4}n + \tfrac{1}{2}\sqrt{n} - \tfrac{3}{8}$.

    We now prove the first part of the statement. Let us thus fix an odd integer $n\in \mathbb{N}$. We first aim to find values of $s,t,\ell$ such that $n=f(s,t,\ell)$ and $s+t+\ell$ is as small as possible. The result then follows from \Cref{lemma:general_construction}\ref{enum:general_construction:1}.
    \begin{claimlabeled}[thm:construction_odd]
        \label{claim:n_f(s,t,l)}
        There exist $s,t,\ell \in \mathbb{N}$ such that $n= f(s,t,\ell)$ and $s+t+\ell \leq \sqrt{n} + 4 n^{1/4} + \frac{17}{4}$.
    \end{claimlabeled}
    \begin{proofclaim}
        If $n=1$ then we take $s=t=\ell=0$. If $n=3$ then we take $s=t=0$ and $\ell=1$. Assume now that $n\geq 5$.
        
        Let $p$ be the smallest even integer with $p\geq \sqrt{n} -1$ and $u = \left\lceil \tfrac{1}{2}\sqrt{(p+1)^2-n} \right\rceil$.
        Note that $u$ is well defined since $p+1 \geq \sqrt{n}$. 
        Let $s=\tfrac{1}{2}p + u$ and $t=\tfrac{1}{2}p -u$. It is straightforward to check that $t\geq 0$ for $n\geq 5$. By definition, $f(s,t,0) = (p+1)^2-4u^2$, which is at most $n$ by choice of $u$.    
        Let $\ell = \frac{1}{2}(n-f(s,t,0))$. 
        Note that $\ell$ is non-negative. Moreover, $\ell$ is indeed an integer since both $n$ and $f(s,t,0)$ are odd. Furthermore, we have $n=f(s,t,\ell)$ since, for any $s,t,\ell \in \mathbb{N}$ we have
        \[
            f(s,t,\ell) = f(s,t,0) + 2\ell
        \]
        by definition of $f$.
        It remains to show $s+t+\ell\leq \sqrt{n} + 4 \cdot n^{1/4} + \frac{17}{4}$. By definition, we have $s+t =p \leq \sqrt{n}+1$. To bound $\ell$, observe that by definition of $u$ we have 
        \begin{align*}
            f(s,t,0) = (p+1)^2- 4u^2 &\geq (p+1)^2 - 4\left(\tfrac{1}{2}\sqrt{(p+1)^2-n} + 1\right)^2\\
            &= n - 4\sqrt{(p+1)^2-n} -4.
        \end{align*}
        Hence, $\ell = \tfrac{1}{2}(n-f(s,t,0)) \leq 2\sqrt{(p+1)^2-n}+2$.
        By choice of $p$, we have $p+1\leq \sqrt{n}+2$, so $(p+1)^2-n\leq 4\sqrt{n}+4$. Hence,
        \[
            \ell \leq 2\sqrt{4\sqrt{n}+4}+2 = 4\sqrt{\sqrt{n}+1} +2 \leq 4n^{1/4} +\frac{13}{4},
        \]
        where in the last inequality we use that the function $x\mapsto \sqrt{\sqrt{x}+1}-x^{1/4}$ is decreasing over $\mathbb{R}^+$ and $n\geq 5$. The claim follows.
    \end{proofclaim}
    Let $T=\Tcal(s,t,\ell)$, where $s,t,\ell$ are as in Claim~\ref{claim:n_f(s,t,l)}.
    By \Cref{lemma:general_construction}\ref{enum:general_construction:1}, it follows that 
    $\dicutbis(T) \leq \tfrac{1}{8}n^2 - \tfrac{1}{4}n + \tfrac{1}{2}\sqrt{n} + 2n^{1/4} + \tfrac{9}{4}$.
\end{proof}

\subsection{Odd partitions}

We finally consider partitions of tournaments with an odd number of vertices. Compared to bisections, the third-order term now lies in $O(n^{2/3})$ instead of $O(n^{1/2})$.

\constructionoddpartition*

\begin{proof}
    Let $n$ be an arbitrary positive odd integer. Similarly to the proof of the previous theorem, we choose $s,t,\ell \in \mathbb{N}$ such that $n= f(s,t,\ell)$ and then conclude by Lemma~\ref{lemma:general_construction}\ref{enum:general_construction:2}.
    We let $s\in \mathbb{N}$ be the largest integer such that $f(s,2s^2, 0) \leq n$. For this value of $s$, we let $t$ be the largest integer such that $f(s,t,0)\leq n$, so $t\geq 2s^2$. We note that
    \[
        f\left(s,2s^2+6s+7,0\right) \geq f\left(s+1,2(s+1)^2,0\right) > n,
    \]
    where the first inequality holds by definition of $f$ and the second one by choice of $s$. This shows that, by choice of $t$, 
    \[
        2s^2\leq t \leq 2s^2 + 6s + 6.
    \]
    We finally let $\ell = \frac{1}{2}\big(n-f(s,t,0)\big)$, which is non-negative by choice of $s$ and $t$, and we have $n=f(s,t,\ell)$ by definition of $f$.
    By choice of $t$, we have 
    \[
        \ell = \tfrac{1}{2}\big(n-f(s,t,0)\big) <  \tfrac{1}{2}\big(f(s,t+1,0)-f(s,t,0)\big) =2s+1,
    \]
    so $\ell \leq 2s$.
    Let $T = \Tcal(s,t,\ell)$, so $T$ is a tournament of order $n$, and by \Cref{lemma:general_construction}\ref{enum:general_construction:2} together with the observations above, we have
    \begin{align*}
        \dicut(T) \leq \tfrac{1}{8}n^2 - \tfrac{1}{4}n + \tfrac{1}{2}(s^2+t+\ell) + \tfrac{1}{8}
        \leq \tfrac{1}{8}n^2 - \tfrac{1}{4}n + \tfrac{3}{2}s^2 + O(s). 
    \end{align*}
    Since $n = f(s,t,\ell) \geq  8s^3$, we have $s\leq \frac{1}{2}n^{1/3}$, and it follows that
    \[
        \dicut(T) \leq \tfrac{1}{8}n^2 - \tfrac{1}{4}n + \tfrac{3}{8}n^{2/3} +O(n^{1/3}). \qedhere 
    \]
\end{proof}

\section{General lower bounds}
\label{sec:general_lower_bound}

This section is devoted to proving Theorem~\ref{thm:general_lower_bound} in the following more general form.

\begin{theorem}
    \label{thm:general_lower_bound_precise}
    Every tournament $T$ of order $n$ satisfies $\dicutbis(T) \geq \tfrac{1}{8}n^2-\tfrac{1}{2}\rho(T) - \tfrac{1}{8}$.
    Moreover, if $n$ is even then $ \dicutbis(T) \geq \tfrac{1}{8}n^2-\tfrac{1}{2}\rhoe(T)$.
\end{theorem}

Theorem~\ref{thm:general_lower_bound} follows from Theorem~\ref{thm:general_lower_bound_precise} and Proposition~\ref{prop:upper_bound_rho}.
We divide the proof of Theorem~\ref{thm:general_lower_bound_precise} into Lemmas~\ref{lemma:general_bound_even} and~\ref{lemma:general_bound_odd} below. 

\begin{lemma}
    \label{lemma:general_bound_even}
    Every tournament $T$ of even order $n$ satisfies $\dicutbis(T) \geq \tfrac{1}{8}n^2 - \tfrac{1}{2}\rhoe(T)$.
\end{lemma}
\begin{proof}
    Let $n=2k$ and $(v_i)_{i\in [n]}$ be a labelling of $V(T)$ with $d^+(v_1)\leq d^+(v_2) \leq \ldots \leq d^+(v_n)$.
    Note that, for every $i\in [k]$,
    \[
    0\leq d^+(v_{2i}) - d^+(v_{2i-1}) \leq  \rhoe(T)
    \]
    by definition of $\rhoe(T)$. 
    For every $0\leq i\leq k$ we let $(X_i,Y_i)$ be the bisection of $T$ where
    \begin{align*}
        X_i &= \{ v_{2j-1} : 1\leq j \leq i\} \cup \{ v_{2j} : i+1\leq j \leq k\}\\
        \text{and} \quad Y_i &=\{ v_{2j} : 1\leq j \leq i\} \cup \{ v_{2j-1} : i+1\leq j \leq k\}.
    \end{align*}
    Observe that, for every $0\leq i\leq k-1$, by \Cref{prop:formula_diff_X} $\diff_T(X_i)$ and $\diff_T(X_{i+1})$ differ by precisely $2|d^+(v_{2i+2}) - d^+(v_{2i+1})|\leq 2\rhoe(T)$.
    Moreover, by definition, we have $X_0 = Y_k$, so $\diff_T(X_0) = - \diff_T(X_k)$. Hence, one of $\{\diff_T(X_0), \diff_T(X_k)\}$ is non-negative, and one is non-positive. 
    Therefore, up to reversing the sequence $X_0,\dots,X_k$, by Lemma~\ref{lem:reconfiguration_lemma} applied with $\ell=0$ and $c = \rhoe(T)$, there exists a bisection $(X,Y)$ of $T$ such that $|\diff_T(X)| \leq \rhoe(T)$.
    By Proposition~\ref{prop:relation_d_and_diff}, it follows that
    \[
        \dicutbis(T) \geq \minedges_T(X) = \tfrac{1}{2}k^2 - \tfrac{1}{2}|\diff_T(X)| \geq \tfrac{1}{2}k^2- \tfrac{1}2{\rhoe(T)} = \tfrac{1}{8}n^2 - \tfrac{1}{2}{\rhoe(T)}. \qedhere
    \]
\end{proof}

\begin{lemma}
    \label{lemma:general_bound_odd}
    Every tournament $T$ of odd order $n$ admits a bisection $(X,Y)$ with $|\diff_T(X)|\leq \rho(T)$ and satisfies $\dicutbis(T) \geq \tfrac{1}{8}n^2 - \tfrac{1}{2}\rho(T) - \tfrac{1}{8}$.
\end{lemma}
\begin{proof}
    Let $n=2k+1$ and $(u_i)_{i \in [n]}$ be a labelling of $V(T)$ with
    $d^+(u_1) \leq d^+(u_2)\leq \ldots \leq d^+(u_n)$.
    We define a finite sequence of $k$-sets $(X_i)_{i\in [t]}$ as follows.
    Start with $X_1 = \{u_1,\ldots,u_{k}\}$. Next, as long as possible, build $X_{i+1}$ from $X_i$ by choosing an arbitrary index $h\in [n-1]$ such that
    $u_h \in X_i$ and $u_{h+1} \notin X_i$,
    and let $X_{i+1} = (X_i \setminus \{u_h\}) \cup \{u_{h+1}\}$.
    It is straightforward to check that this process terminates at $X_t = \{u_{k+2},\ldots,u_{2k+1}\}$
    after $t-1=k(k+1)$ steps. 
    Observe first that $\diff_T(X_1) \leq 0$. Indeed, since $n=2k+1$, either $d^+(u_1) \leq \ldots \leq d^+(u_k) \leq k$ and
    \begin{align*}
        \diff_T(X_1) = 2\sum_{x\in X_1}(d^+(x) - k) \leq 0
    \end{align*}
    or $k+1\leq d^+(u_{k+1}) \leq \ldots \leq d^+(u_n)$ and by \Cref{prop:formula_diff_X}
    \begin{align*}
        \diff_T(X_1) = 2\sum_{i=k+1}^n(d^-(u_{i}) - k)  = 2\sum_{i=k+1}^n(k-d^+(u_{i}))\leq 0,
    \end{align*}
    as desired. A similar argument implies that $\diff_T(X_t)\geq 0$. Moreover, by construction of the sequence $X_1,\ldots,X_t$, for every $i\in [t-1]$, there exists some $h\in [n-1]$ such that, by Proposition~\ref{prop:formula_diff_X}, we have
    \begin{align*}
        \diff_T(X_{i+1}) = \diff_T(X_{i}) + 2(d^+(u_{h+1}) - d^+(u_h)),
    \end{align*}
    hence $\diff_T(X_{i+1})$ and $\diff_T(X_i)$ differ by at most $2\rho(T)$.
    By \Cref{lem:reconfiguration_lemma}, there exists a bisection $(X,Y)$ such that $|\diff_T(X)| \leq \rho(T)$. Together with \Cref{prop:relation_d_and_diff}, it follows that
    \[
        \minedges_T(X) = \tfrac{1}{2}|X|\cdot |Y| - \tfrac{1}{2}|\diff_T(X)|  \geq \tfrac{1}{2}k(k+1) - \tfrac{1}{2}\rho(T)
        = \tfrac{1}{8}n^2 - \tfrac{1}{2}\rho(T) - \tfrac{1}{8}. \qedhere
    \]
\end{proof}

\section{A stronger lower bound for odd bisections}
\label{sec:bound_odd}

This section is devoted to the proof of Theorem~\ref{thm:bound_odd}. Throughout this section, intuitively, $\epsilon$ should be thought to be close to $\sqrt{2/k}$.
We first prove the following, which restricts the possible out-degrees in a counterexample to Theorem~\ref{thm:bound_odd}.

\begin{lemma}
    \label{lemma:concentrated_degrees}
    For every real number $\epsilon \leq \frac{1}{5}$ and tournament $T$ of odd order $n=2k+1$, $k\geq 11$, one of the following holds:
    \begin{enumerate}[label=(\roman*)]
        \item 
        \label{enumitem:concentrated_degrees:1}
        $T$ admits a bisection $(X,Y)$ such that $|\diff_T(X)| \leq (1-\epsilon)k$; or
        
        \item
        \label{enumitem:concentrated_degrees:2}
        every vertex $v\in V(T)$ has out-degree 
        \[
        d^+_T(v) \in [0,\epsilon k] \cup [(1-\epsilon)k, (1+\epsilon)k] \cup [(2-\epsilon)k,2k].
        \]
    \end{enumerate}
\end{lemma}
\begin{proof}
    Assume for a contradiction that the statement does not hold for some tournament~$T$. Let $\rev{T}$ be the tournament obtained from $T$ by reversing every arc. 
    Observe that the statement does not hold for $\rev{T}$ either, as for any set $X\subseteq V(T)$ we have $\diff_T(X) = - \diff_{\rev{T}}(X)$, and every vertex $v\in V(T)$ satisfies 
    \[
    d^+_T(v) = d^-_{\rev{T}}(v) = 2k-d^+_{\rev{T}}(v).
    \]

    Among all bisections $(X,Y)$ of $T$, let us fix one for which $|\diff_T(X)|$ is minimum. 
    Since~\ref{enumitem:concentrated_degrees:1} does not hold, we have $|\diff_{T}(X)|>(1-\epsilon)k$.
    Observe that $|\diff_T(X)| = |\diff_T(Y)|$, so by symmetry of $X$ and $Y$ we may assume that $|X| = k+1$. Moreover, since $\diff_{T}(U) = - \diff_{\rev{T}}(U)$ for any set $U\subseteq V(T)$, by symmetry of the roles of $T$ and $\rev{T}$ we may assume that 
    $\diff_T(X) \leq 0$, so
    \[
        \diff_T(X) < -(1-\epsilon)k.
    \]
    Using the minimality of $|\diff_T(X)|$, we derive the following.
    
    \begin{claim}
        \label{claim:swapping_X_Y}
        For every $X' \subseteq X$ and $Y'\subseteq Y$ such that $|Y'|\leq |X'| \leq |Y'|+1$, either
        \begin{enumerate}[label={\rm (\alph*)}]
            \item $\displaystyle\sum_{x\in X'}d^+(x) \geq \sum_{y\in Y'}d^+(y) + k\cdot (|X'| - |Y'|)$, or
            \label{enumitem:claim:swapping_X_Y:1}
            \item $\displaystyle\sum_{x\in X'}d^+(x) < \sum_{y\in Y'}d^+(y)+ k\cdot (|X'| - |Y'|) -(1-\epsilon)k $.
            \label{enumitem:claim:swapping_X_Y:2}
        \end{enumerate}
    \end{claim}
    \begin{proofclaim}
        Let $\tilde{X} = (X\setminus X') \cup Y'$. Since $|Y'|\leq |X'| \leq |Y'|+1$, and $|X| = k+1$, observe that $|\tilde{X}| \in \{k,k+1\}$.
        By choice of $X$, we thus have $|\diff_{T}(\tilde{X})| \geq |\diff_{T}(X)|$. Note also that
        \begin{align*}
            \tfrac{1}{2}\diff_{T}(\tilde{X}) &= \sum_{x\in \tilde{X}}(d^+(x) - k)&\text{by Proposition~\ref{prop:formula_diff_X},} \\
            &= \sum_{x\in X}(d^+(x) - k) - \sum_{x\in X'}(d^+(x) - k) + \sum_{y\in Y'}(d^+(y) - k)\\
            &=\tfrac{1}{2}\diff_{T}(X) - \sum_{x\in X'}d^+(x) + \sum_{y \in Y'}d^+(y) + k\cdot (|X'| - |Y'|) &\text{by Proposition~\ref{prop:formula_diff_X}.}
        \end{align*}
        Hence, either $\diff_{T}(\tilde{X}) \leq \diff_{T}(X)$ and~\ref{enumitem:claim:swapping_X_Y:1} holds, or $\diff_{T}(\tilde{X}) \geq -\diff_{T}(X)$ and~\ref{enumitem:claim:swapping_X_Y:2} holds (using the fact that $\diff_{T}(X)<-(1-\epsilon)k$). The claim follows.
    \end{proofclaim}

    Let us consider the partition $(X_1,X_2,X_3)$ of $X$ where
    \[
        X_1 = \{x\in X : d^+(x) \leq \epsilon k\}, \quad  X_3 = \{x\in X: d^+(x) \geq (2-\epsilon)k\}, \quad \text{and} \quad X_2 = X\setminus (X_1\cup X_3).
    \]
    Similarly, let
    \[
        Y_1 = \{y\in Y : d^+(y) \leq \epsilon k\}, \quad  Y_3 = \{y\in Y: d^+(y) \geq (2-\epsilon)k\}, \quad \text{and} \quad Y_2 = Y\setminus (Y_1\cup Y_3).
    \]
    
    We repeatedly apply Claim~\ref{claim:swapping_X_Y} with vertices in these different parts, and eventually obtain that $T$ satisfies~\ref{enumitem:concentrated_degrees:2}, yielding a contradiction.
    We first obtain that vertices in $X_2$ have out-degree at least $k$.
    
    \begin{claim}
        \label{claim:alpha3_geq_k}
        For every vertex $x\in X$, either $d^+(x) < \epsilon k$ or $d^+(x) \geq k$.
    \end{claim}
    \begin{proofclaim}
        This is a consequence of Claim~\ref{claim:swapping_X_Y} applied with $X'=\{x\}$ and $Y'=\emptyset$.
    \end{proofclaim}

    We now obtain some conditions on the degrees in $Y$ by considering a possible swap between vertices $y\in Y$ and $x\in X_1$. We first justify that $X_1$ is non-empty.
    
    \begin{claim}
        \label{claim:X1_nonempty}
        $X_1 \neq \emptyset$.
    \end{claim}
    \begin{proofclaim}
        Assume for a contradiction that $X_1 = \emptyset$. Then, by definition of $X_1$ and by Claim~\ref{claim:alpha3_geq_k}, this implies that every vertex $x\in X$ has out-degree at least $k$. Together with Proposition~\ref{prop:formula_diff_X}, we obtain
        $
            \diff_{T}(X) = 2\sum_{x\in X}(d^+(x) - k)
            \geq 0
        $,
        a contradiction.
    \end{proofclaim}

    From now on, let us fix a vertex $x_1\in X_1$ such that $d^+(x_1) = \max \{d^+(x) : x\in X_1\}$,
    which exists by Claim~\ref{claim:X1_nonempty}.
    We are able to derive the following, which in particular implies that vertices in $Y_2$ have out-degree at least $(1-\epsilon)k$. 

    \begin{claim}
        \label{claim:Y1_before_X1}
        For every vertex $y\in Y$, either $d^+(y) \leq d^+(x_1) \leq  \epsilon k$ or $d^+(y) \geq (1-\epsilon)k + d^+(x_1)$.
    \end{claim}
    \begin{proofclaim}
        This is a consequence of Claim~\ref{claim:swapping_X_Y} applied with $X'=\{x_1\}$ and $Y'= \{y\}$, together with the fact that $d^+(x_1)\leq \epsilon k$ by definition of $X_1$. 
    \end{proofclaim}

    So far, we obtained that vertices in $X_2\cup Y_2$ have out-degree at least $(1-\epsilon)k$. To reach a contradiction, it remains to show that they also have out-degree at most $(1+\epsilon)k$. With the following claim, we actually only have to prove it for vertices in $X_2$ (unless $X_2 =\emptyset$).

    \begin{claim}
        \label{claim:Y2_before_X2}
        For every $x\in X_2$ and $y\in Y_2$, $d^+(y) \leq d^+(x)$.
    \end{claim}
    \begin{proofclaim}
        Assume that $X_2\neq \emptyset$ and $Y_2\neq \emptyset$, for otherwise the claim holds vacuously, and let us fix $x\in X_2$ and $y\in Y_2$.
        By Claim~\ref{claim:swapping_X_Y} applied with $X'=\{x\}$ and $Y'=\{y\}$, either
        \[
            d^+(y) \leq d^+(x) \quad \text{or} \quad d^+(y) > d^+(x) + (1-\epsilon)k.
        \]
        In the former case, the claim follows. Assume for a contradiction that the latter case holds. Since $x\in X_2$, by Claim~\ref{claim:alpha3_geq_k} we have $d^+(x) \geq k$. It follows that
        $d^+(y)> k + (1-\epsilon)k = (2-\epsilon)k$,
        hence $y\in Y_3$, a contradiction.
    \end{proofclaim}

    To leverage on Claim~\ref{claim:Y2_before_X2}, we first show that $Y_2$ and $X_2$ are non-empty.

    \begin{claim}
    \label{claim:X2_nonempty}
        $X_2 \neq \emptyset$ and $Y_2 \neq \emptyset$.
    \end{claim}
    \begin{proofclaim}
        Since all vertices in $X_1 \cup Y_1$ have out-degree at most $\epsilon k$, by Proposition~\ref{prop:number_vertices_smalldegree}, $|X_1 \cup Y_1| \leq 2 \epsilon k+1$.
        Similarly, all vertices in $X_3\cup Y_3$ have in-degree at most $2k-(2k-\epsilon k) =\epsilon k$, so by Proposition~\ref{prop:number_vertices_smalldegree} $|X_3 \cup Y_3| \leq 2\epsilon k+1$.
        Using that $\epsilon \leq 1/5$ and $k\geq 11$, we have
        \begin{align*}
            |X_2| &= |X|- |X_1|-|X_3| \geq k+1-2(2\epsilon k+1)\geq \tfrac{1}{5}k -1 >0\\
        \text{and} \qquad |Y_2| &= |Y|- |Y_1|-|Y_3| \geq k-2(2\epsilon k+1)
            \geq \tfrac{1}{5}k -2 >0. \qedhere
        \end{align*}
    \end{proofclaim}

    Let us thus fix $x_2\in X_2$ such that $d^+(x_2) = \max\{ d^+(x) : x\in X_2\}$, and $y_2\in Y_2$ such that $d^+(y_2) = \min \{d^+(y) : y\in Y_2\}$,
    which both exist by Claim~\ref{claim:X2_nonempty}.
    By Claim~\ref{claim:swapping_X_Y} applied with $X'= \{x_1,x_2\}$ and $Y'=\{y_2\}$, we have
    \[
        d^+(y_2) \leq d^+(x_1) + d^+(x_2) - k \qquad \text{or} \qquad d^+(y_2) > d^+(x_1) + d^+(x_2) -\epsilon k.
    \]
    In the former case, by definition of $X_2$, it follows that 
    \[
    d^+(y_2) < d^+(x_1) + (2-\epsilon)k - k = d^+(x_1) + (1-\epsilon)k,
    \]
    and $d^+(y_2) > \epsilon k$ by definition of $Y_2$. This contradicts Claim~\ref{claim:Y1_before_X1}. 

    Therefore, assume that $d^+(y_2) > d^+(x_1) + d^+(x_2) -\epsilon k$.
    Recall that every vertex in $X_2\cup Y_2$ has out-degree at least $(1-\epsilon)k$ by Claims~\ref{claim:alpha3_geq_k} and~\ref{claim:Y1_before_X1}, and they all have out-degree at most $d^+(x_2)$ by definition of $x_2$ and Claim~\ref{claim:Y2_before_X2}.
    Hence, if $d^+(x_2) \leq (1+\epsilon)k$, $T$ satisfies~\ref{enumitem:concentrated_degrees:2}, a contradiction. 
    Therefore, we have $d^+(x_2) > (1+\epsilon)k$, and thus
    \[
        d^+(y_2) > d^+(x_1) + k.
    \]
    By Claims~\ref{claim:Y1_before_X1} and~\ref{claim:Y2_before_X2}, and by choice of $y_2$, observe that all vertices in $T$ have out-degree at most $d^+(x_1)$ or at least $d^+(y_2)$.
    It follows that
    \[
        \rho(T) \geq d^+(y_2) - d^+(x_1) > k.
    \]
    Since $\rho(T)$ is an integer, we thus have $\rho(T)> \frac{1}{2}|V(T)|$, a contradiction to 
    Proposition~\ref{prop:upper_bound_rho}.
\end{proof}

The remainder of the proof of Theorem~\ref{thm:bound_odd} is intuitively divided into three lemmas, which distinguish three possible cases for the out-degree sequence of the considered tournament $T$, for which we need the following definition.
Let $T$ be a tournament of odd order $n=2k+1$. The {\it degree-partition} of $T$ is the partition $(V_1,V_2,V_3)$ of $V(T)$ where
\begin{itemize}
    \item $V_1 = \{v\in V(T) : d^+(v) \leq 2k/3\}$,
    \item $V_2 = \{v\in V(T) : 2k/3 < d^+(v) < 4k/3\}$, and
    \item $V_3 = \{v\in V(T) : d^+(v) \geq 4k/3\}$.
\end{itemize}
When $n$ is odd, either the three sets $V_1$, $V_2$, $V_3$ have odd order, or exactly one has. By symmetry of $V_1$ and $V_3$, this leaves us three possible cases to consider, which correspond exactly to Lemmas~\ref{lemma:even_odd_even},~\ref{lemma:odd_odd_odd},~and~\ref{lemma:odd_even_even}.
For convenience, we state them in terms of $\diff_T(X)$ instead of $\minedges_T(X)$. We then put the pieces together and derive Theorem~\ref{thm:bound_odd} using Proposition~\ref{prop:relation_d_and_diff}.

A {\it matching} $M$ of a tournament $T$ is a collection $(\{u_i,v_i\})_{i\in [k]}$ of pairwise-disjoint pairs of vertices of $T$. It is {\it perfect} if every vertex of $T$ is spanned by $M$.

\begin{lemma}
    \label{lemma:even_odd_even}
    Let $T$ be a tournament of order $n = 2k+1$ with degree-partition $(V_1,V_2,V_3)$. If $|V_1|$ and $|V_3|$ are even and $|V_2|$ is odd, then $T$ admits a bisection $(X,Y)$ such that $|\diff_T(X)| \leq \tfrac{2}{3}k + 4$.
\end{lemma}
\begin{proof}
    Let $v\in V_2$ be an arbitrary vertex. Up to considering the tournament obtained from $T$ by reversing all the arcs, we assume that $d^+_T(v) \leq k$. Let $T' = T-v$.
    Let $M= (\{u_i,v_i\})_{i\in [k]}$ be a perfect matching of $T'$ such that:
    \begin{enumerate}[label=(\alph*)]
        \item for every $i\in [k]$, $\{u_i,v_i\}$ is included in one of the sets $V_1$, $V_2$, $V_3$; and
        \label{enumitem:even_odd_even:1}
        \item with respect to~\ref{enumitem:even_odd_even:1}, the number of pairs $\{u_i,v_i\}$ such that $|N^+_T(v) \cap \{u_i,v_i\}|=1$ is minimum.
        \label{enumitem:even_odd_even:2}
    \end{enumerate}

    Note that such a matching exists as $|V_1|$, $|V_2 \setminus \{v\}|$, and $|V_3|$ are all even. Moreover, there are at most three pairs $\{u_i,v_i\}$ such that $|N^+_T(v) \cap \{u_i,v_i\}|=1$. Indeed, if there are four such pairs, then two of them, say $\{u_i,v_i\}$ and $\{u_j,v_j\}$, are included in the same set $V_1$, $V_2$, or $V_3$.
    By symmetry, assume that $N^+_T(v) \cap \{u_i,v_i,u_j,v_j\} = \{u_i,u_j\}$, then
    \[
        M' = M \setminus \{\{u_i,v_i\},\{u_j,v_j\}\} \cup \{ \{u_i,u_j\}, \{v_i,v_j\}\}
    \]
    satisfies~\ref{enumitem:even_odd_even:1}, and thus contradicts~\ref{enumitem:even_odd_even:2}.
    Now, observe that every vertex $u\in V(T')$ satisfies 
    \[
        d^+_T(u) - 1\leq d^+_{T'}(u) \leq d^+_T(u).
    \]
    Therefore, for every $i\in [k]$, we have
    \[
        |d^+_{T'}(u_i) - d^+_{T'}(v_i)| \leq |d^+_T(u_i) - d^+_T(v_i)| + 1 \leq \tfrac{2}{3}k + 1,
    \]
    where the last inequality holds by definition of the degree-partition $(V_1,V_2,V_3)$.

    For every $0\leq i\leq k$, let $(X_i,Y_i)$ be the bisection of $T'$ where
    \[
        X_i = \{u_j : 1\leq j \leq i\} \cup \{v_j : i+1\leq j \leq k\}
    \]
    and $Y_i = V(T')\setminus X_i$.
    By \Cref{prop:formula_diff_X} and the above, for every $i\in [k]$, $\diff_{T'}(X_{i-1})$ and $\diff_{T'}(X_i)$ differ by at most $2(\frac{2}{3}k+1)$. 
    Note also that $X_0 = Y_k$, so $\diff_{T'}(X_0) = -\diff_{T'}(X_k)$. Hence, up to reversing the sequence $X_0,\ldots,X_k$, by Lemma~\ref{lem:reconfiguration_lemma} applied with $\ell = 0$ and $c=\frac{2}{3}k+1$, there exists a bisection $(X,Y)$ of $T'$ such that $|\diff_{T'}(X)| \leq \tfrac{2}{3}k +1$ and, for every $i\in [k]$, we have $|X\cap \{u_i,v_i\}| = 1$.

    By symmetry of the roles of $X$ and $Y$, since $\diff_{T'}(X) = -\diff_{T'}(Y)$, we assume without loss of generality that 
    $0\leq \diff_{T'}(X)\leq \tfrac{2}{3}k +1$.
    We thus have
    \begin{align}
        \diff_T(X\cup \{v\}) &= e_T(X,Y) - e_T(Y,X) + |N^+_T(v) \cap Y| - |N^-_T(v)\cap Y|\nonumber \\
        &= \diff_{T'}(X) + 2 \cdot |N^+_T(v) \cap Y|-k. \label{eq:1}
    \end{align}
    By construction of the matching $M$, each pair $\{u_i,v_i\}$, except at most three of them, is included in $N^+_T(v)$ or in $N^-_T(v)$. Since $Y$ intersects each pair $\{u_i,v_i\}$ in exactly one vertex, we have
    \[
       \tfrac{1}{2}(d^+_T(v) -3) \leq |N^+_T(v)\cap Y|\leq \tfrac{1}{2}(d^+_T(v) -3)+3.
    \]
    Since $\frac{2}{3}k\leq d^+_T(v)\leq k$, we have $-\tfrac{1}{3}k - 3\leq 2|N^+_T(v)\cap Y|-k\leq 3$.
    Together with~\eqref{eq:1}, this implies
    \begin{equation*}
        |\diff_T(X\cup \{v\})| = \big|\diff_{T'}(X) + 2\cdot |N^+_T(v)\cap Y| - k\big| \leq \max \{\tfrac{2}{3}k+4, \tfrac{1}{3}k+3\} = \tfrac{2}{3}k+4. \qedhere
    \end{equation*}
\end{proof}

\begin{lemma}
    \label{lemma:odd_odd_odd}
    Let $T$ be a tournament of order $n = 2k+1$ with degree-partition $(V_1,V_2,V_3)$. If $|V_1|$, $|V_2|$, and $|V_3|$ are odd, then $T$ admits a bisection $(X,Y)$ such that $|\diff_T(X)| \leq \tfrac{9}{10}k +1$.
\end{lemma}
\begin{proof}
    If $k \leq 10$, then $\frac{9}{10}k+1\ge k$, and the result follows from \Cref{prop:upper_bound_rho} and \Cref{lemma:general_bound_odd}. We thus assume that $k\geq 11$.
    Let $\epsilon = \frac{1}{10}-\frac{1}{k}$. We show the existence of a bisection $(X,Y)$ with $|\diff_T(X)| \leq (1-\epsilon)k$, implying the statement. Since $\epsilon \leq 1/5$ and $k\geq 11$, by Lemma~\ref{lemma:concentrated_degrees} we may assume that 
    \begin{itemize}
        \item $V_1 = \left\{v\in V(T) : d^+_T(v) \leq \epsilon k\right\}$,
        \item $V_2 = \left\{v\in V(T) : (1-\epsilon)k\leq d^+_T(v) \leq (1+\epsilon)k\right\}$, and
        \item $V_3 = \left\{v\in V(T) : d^+_T(v) \geq (2-\epsilon)k\right\}$.
    \end{itemize}
    Let $v_1\in V_1$ and $v_3\in V_3$ be two arbitrary vertices, let $T'= T - \{v_1,v_3\}$, and let $(V_1',V_2',V_3')$ be the degree-partition of $T'$. Every vertex $v\in V(T')$ satisfies
    \[
        d^+_T(v) -2\leq d^+_{T'}(v) \leq d^+_T(v).
    \]
    Since $k\geq 6$ and by choice of $\epsilon$ we have that:
    \begin{itemize}
        \item every vertex $v\in V_1\setminus \{v_1\}$ satisfies $d^+_{T'}(v) \leq \epsilon k\leq \tfrac{2}{3}(k-1)$;
        \item every vertex $v\in V_2$ satisfies
        $\frac{2}{3}(k-1) < (1-\epsilon)k-2 \leq d^+_{T'}(v) \leq (1+\epsilon)k<\tfrac{4}{3}(k-1)$; and
        
        \item every vertex $v\in V_3\setminus \{v_3\}$ satisfies $d^+_{T'}(v) \geq (2-\epsilon)k-2\geq \tfrac{4}{3}(k-1)$.
    \end{itemize}
    This shows that $V_1' = V_1 \setminus \{v_1\}$, $V_2' = V_2$, and $V_3' = V_3\setminus \{v_3\}$. In particular, $|V_1'|$ and $|V_3'|$ are even, and $|V_2'|$ is odd. 
    Hence, by Lemma~\ref{lemma:even_odd_even}, $T'$ admits a bisection $(X,Y)$ such that 
    \begin{equation}
        |\diff_{T'}(X)| = |\diff_{T'}(Y)| \leq \tfrac{2}{3}(k-1)+4 = \tfrac{2}{3}k+\tfrac{10}{3}.
        \label{eq:6}
    \end{equation}
    By symmetry of $X$ and $Y$, assume that $|X| = k$ and $|Y|=k-1$. Note that $(X,Y\cup \{v_1,v_3\})$ is a bisection of $T$, and that
    \begin{align}
        |\diff_T(X)| &=  \Big|e_{T'}(X,Y) -  e_{T'}(Y,X) + |N^-_T(v_1)\cap X| + |N^-_T(v_3)\cap X| \nonumber\\
        & \hspace{4.35cm} - |N^+_T(v_1)\cap X| - |N^+_T(v_3)\cap X| \Big| \nonumber\\
        &= \Big|\diff_{T'}(X) +k - 2|N^+_T(v_1)\cap X| -k+ 2|N^-_T(v_3) \cap X| \Big| \nonumber\\
        &\leq \big|\diff_{T'}(X)\big| + 2\cdot \big||N^+_T(v_1)\cap X| - |N^-_T(v_3) \cap X| \big|.\label{eq:2}
    \end{align}
    
    Since $v_1\in V_1$ and $v_3\in V_3$, we have $0\leq d^+_T(v_1)\leq \epsilon k$ and $0\leq d^-_T(v_3) = 2k-d^+_T(v_3) \leq \epsilon k$. Hence, it follows from~\eqref{eq:6} and~\eqref{eq:2} that
    \[
    |\diff_T(X)| \leq \tfrac{2}{3}k+\tfrac{10}{3}+ 2\epsilon k \leq (1-\epsilon)k,
    \]
    where the last inequality holds by choice of $\epsilon$ and since $k\geq 10$.  The lemma follows.
\end{proof}

Our next goal is to prove Lemma~\ref{lemma:odd_even_even}, that is the case when $|V_2|$ is even and exactly one of $\{|V_1|,|V_3|\}$ is odd.
To prove Lemma~\ref{lemma:odd_even_even}, given some tournament $T$, our goal is to remove some vertex $v$ with small out-degree and to show that $T-v$ admits a bisection $(X,Y)$ with $\diff_{T-v}(X)$ being close to $k$, that is $\diff_{T-v}(X)= k\pm O(\sqrt{k})$. At the end, putting back $v$ to $X$ yields our desired bisection.
For technical reasons, we cannot prove this directly on $T-v$, but on a possibly smaller tournament $T'$.
We first prove the following technical lemma, which in the main proof will be applied to this smaller tournament $T'$. Intuitively speaking, $h$ should be thought of as (roughly) half of the number of vertices removed from the original tournament $T$ to obtain $T'$, which is at most~$O(\sqrt{k})$.

\begin{lemma}
\label{lemma:unbalanced_cut_even}
Let $0<\epsilon <1$ be a real number, $k,h\geq 0$ be integers, and $T=(V,A)$ be a tournament of order $2k$ with a vertex-partition $(V_1,V_2,V_3)$ such that:
\begin{enumerate}[label=(\roman*)]
\item every vertex $v\in V_1$ satisfies $d^+(v) \leq \epsilon (k + h)$;
\label{enum:lemma_20:ii}
\item every vertex $v\in V_2$ satisfies
$(1-\epsilon)(k+h) - 2h -1 \leq d^+(v) \leq (1+\epsilon)(k+h)$;
\label{enum:lemma_20:iii}
\item every vertex $v\in V_3$ satisfies
$d^-(v) \leq \epsilon (k + h)$; and
\label{enum:lemma_20:iv}
\item $|V_1| = |V_3| \leq 2\epsilon (k+h)< k/2$.
\label{enum:lemma_20:v}
\end{enumerate}
Then $T$  admits a bisection $(X,Y)$ such that
\[
    k -4\epsilon(k+h) - h -1 \leq \diff_T(X) \leq k+2\epsilon(k+h) + 3h +1.
\]
\end{lemma}

\begin{proof}
Let $r= |V_1|=|V_3|$.
We fix an arbitrary matching $M=(\{u_i,v_i\})_{i\in [r]}$, such that, for every $i\in [r]$, $u_i\in V_1$ and $v_i \in V_3$.
For every vertex $v\in V$, let
\[
    w(v)=
    \begin{cases}
        d^+(v) &\text{if $v\in V_2$}\\
        \tfrac{1}{2}(d^+(u_i) +d^+(v_i)) &\text{if $v\in V_1\cup V_3$, where $i$ is such that $v\in \{u_i,v_i\}$.}
    \end{cases}
\]
We let $x_1,\ldots,x_{2k}$ be a labelling of $V$ such that:
\begin{itemize}
    \item for every $1\leq i\leq j\leq 2k$, $w(x_i) \leq w(x_j)$, and
    \item for every $i\in [r]$, $u_i$ and $v_i$ appear consecutively along $x_1,\dots,x_{2k}$.
\end{itemize}
Note that $w(v)$ is an integer if $v\in V_2$, and that $w(v)$ is an integer or half-integer if $v\in V_1\cup V_3$. Hence, we can partition the vertices of $T$ into $(\Lcal,\Mcal,\Rcal)$ where
\[
    \Lcal =\{v\in V: w(v) \leq k-1\}, \quad \Mcal = \{v\in V : w(v) = k-\tfrac{1}{2}\}, \quad \text{and} \quad \Rcal =\{v\in V : w(v) \geq k\}.
\]

Let $Y'= \{x_1,\ldots,x_k\}$ and $X' = \{x_{k+1},\ldots,x_{2k}\}$. 
By~\ref{enum:lemma_20:v},
$
|V_1|+|V_3| \leq 4\epsilon(k+h) <k
$.
Hence, since $|Y'|=|X'|=k$, both $Y'$ and $X'$ contain a vertex of $V_2$. We fix $y^\star \in Y' \cap V_2$ and $x^\star \in X'\cap V_2$.
We now define $(X,Y)$ from $(X',Y')$ as follows.

If $|\Rcal| \geq |\Lcal|$ then we let
\[
    X=
    \begin{cases}
        X' &\text{if $x_{k+1} \in V_2$},\\
        X' &\text{if $x_{k+1} \in V_1\cup V_3$ and $\{x_{k+1},x_{k+2}\} \in M$},\\
        (X' \cup \{x_{k}\})\setminus \{x^\star\} &\text{if $x_{k+1} \in V_1\cup V_3$ and $\{x_{k},x_{k+1}\} \in M$.}
    \end{cases}
\]
and $Y= V(T)\setminus X$. 
Otherwise, if $|\Lcal|>|\Rcal|$, then we let 
\[
    Y=
    \begin{cases}
        Y' &\text{if $x_{k} \in V_2$},\\
        Y' &\text{if $x_{k} \in V_1\cup V_3$ and $\{x_{k-1},x_{k}\} \in M$},\\
        (Y' \cup \{x_{k+1}\})\setminus \{y^\star\} &\text{if $x_{k} \in V_1\cup V_3$ and $\{x_{k},x_{k+1}\} \in M$.}
    \end{cases}
\]
and $X= V(T)\setminus Y$.
Note that, by construction, every pair $\{u_i,v_i\}$ is either included in $X$ or disjoint from $X$. We have the following.

\begin{claim}
    \label{claim:lb_X}
    $\diff_T(X) \geq  k-4\epsilon (k+h)-h-1$.
\end{claim}
\begin{proofclaim}
    Assume first that $|\Rcal| \geq |\Lcal|$. Observe that
$2k = \left(|\Rcal | + \tfrac{1}{2}|\Mcal|\right) + \left(|\Lcal | + \tfrac{1}{2}|\Mcal|\right)$,
so $|\Rcal \cup \Mcal|\geq |\mathcal{R} | + \frac{1}{2}|\Mcal| \geq k$. In particular, since $|\Rcal \cup \Mcal|\geq k$ and vertices matched in $M$ have the same value under $w$, the construction of $X$ implies that $X\subseteq \Mcal \cup \Rcal $. Therefore,
\begin{align*}
    \diff_T(X) 
    &= 2\sum _{x\in X}(d^+(x) - k + \tfrac{1}{2}) &\text{by Proposition~\ref{prop:formula_diff_X}},\\
    &= 2\sum _{x\in X}(w(x) - k + \tfrac{1}{2}) &\text{by definition of $w$ and construction of $X$,}\\
    &= 2\sum_{x\in X\cap \Rcal} (w(x) - k +\tfrac{1}{2}) &\text{since $X\subseteq \Mcal \cup \Rcal$ and by definition of $\Mcal$,}\\
    &\geq |X\cap \Rcal| &\text{by definition of $\Rcal$.}
\end{align*}
Since $|\Rcal| \geq k-\frac{1}{2}|\Mcal|$, by construction of $X$ and $X'$ we have 
\[
    \diff_T(X) \geq |X\cap \Rcal| \geq |X'\cap \Rcal| - 1 = \min \{ k,|\mathcal{R}|\}-1 \geq k-\tfrac{1}{2}|\Mcal|-1.
\]

When $|\Lcal| > |\Rcal|$, the argument is similar, we give it for completeness. By construction, we have $|\Lcal \cup \Mcal|\geq |\Lcal| + \frac{1}{2}|\Mcal| \geq k$ and since vertices matched in $M$ have the same value under $w$, $Y\subseteq \Lcal \cup \Mcal$. We have
\begin{align*}
    \diff_T(X) 
    &= 2\sum_{y\in Y}(d^-(y) - k + \tfrac{1}{2})&\text{by Proposition~\ref{prop:formula_diff_X}},\\
    &= 2\sum _{y\in Y}(k - \tfrac{1}{2} - d^+(y))\\
    &= 2\sum _{y\in Y}(k - \tfrac{1}{2} - w(y)) &\text{by definition of $w$ and construction of $Y$,}\\
    &= 2\sum_{y\in Y\cap \Lcal} (k - \tfrac{1}{2} - w(y)) &\text{since $Y\subseteq \Mcal \cup \Lcal$ and by definition of $\Mcal$,}\\
    &\geq |Y\cap \mathcal{L}| \geq k-\tfrac{1}{2}|\Mcal| -1.
\end{align*}
In both cases, we obtain that $\diff_T(X) \geq k-\tfrac{1}{2}|\Mcal| -1$. 
Recall that $\mathcal{M} \subseteq V_1\cup V_3$, since $w(v) \in \mathbb{N}$ for every $v\in V_2$. Therefore, by~\ref{enum:lemma_20:v}, it follows that
$\diff_T(X) \geq k- 2\epsilon(k+h)-1 \geq k- 4\epsilon(k+h)-h-1$.
\end{proofclaim}

Our goal is now to show the existence of a sequence $X=X_1,\ldots,X_t=Y$ such that, for any $i\in [t-1]$, $\diff_T(X_i)$ and $\diff_T(X_{i+1})$ differ by at most $6\epsilon(k+h)+4h+2$.
We can then conclude with \Cref{lem:reconfiguration_lemma}.
We build such a sequence recursively. We further maintain that, for every $i\in [t]$ and for every $j \in [r]$, $|X_i \cap \{u_j,v_j\}| \in \{0,2\}$, which is clearly satisfied for $X$ and $Y$ by construction.
We let $X_1=X$. Assume we already built $X_1,\dots,X_i$. We stop the construction if $X_i = Y$. Otherwise, since $|X_i \cap \{u_j,v_j\}| \in \{0,2\}$ for every $j\in [r]$, one of the following cases holds, and we apply it to build $X_{i+1}$.

\begin{case}{1}
    There exist $v\in (V_2\cap X_i) \setminus Y$ and $w\in (V_2\cap Y) \setminus X_i$.
\end{case}
\begin{indentblock}
In this case, we let $X_{i+1} = (X_i \setminus \{v\})\cup \{w\}$.
By Proposition~\ref{prop:formula_diff_X}, we have
\[
    |\diff_T(X_{i+1}) - \diff_T(X_i)| = 2\left|d^+(w) - d^+(v)\right| \leq 4\epsilon(k+h) +4h +2, 
\]
where the inequality holds by~\ref{enum:lemma_20:iii} as $\{v,w\} \subseteq V_2$.
\end{indentblock}

\begin{case}{2}
    There exist $1\leq j\neq j' \leq r$ such that $\{u_j,v_j\}\subseteq X_i \setminus Y$ and $\{u_{j'},v_{j'}\}\subseteq Y \setminus X_i$.
\end{case}
\begin{indentblock}
In this case, we let $X_{i+1} = (X_i \setminus \{u_j,v_j\})\cup \{u_{j'},v_{j'}\}$.
By Proposition~\ref{prop:formula_diff_X}, we have
\begin{align*}
    |\diff_T(X_{i+1}) - \diff_T(X_i)| &= \left|2(d^+(u_{j'}) - d^+(u_j)) + 2(d^+(v_{j'}) - d^+(v_j))\right|\\
    &= \left|2(d^+(u_{j'}) - d^+(u_j)) + 2(d^-(v_{j}) - d^-(v_{j'}))\right| \leq 4\epsilon(k+h), 
\end{align*}
where the inequality holds by~\ref{enum:lemma_20:ii} and~\ref{enum:lemma_20:iv} as $\{u_j,u_{j'}\} \subseteq V_1$ and $\{v_j,v_{j'}\} \subseteq V_3$.
\end{indentblock}

\begin{case}{3}
    There exist $j \in [r]$ and $\{v,w\} \subseteq V_2$ such that $\{u_j,v_j\}\subseteq X_i \setminus Y$ and $\{v,w\}\subseteq Y \setminus X_i$.
\end{case}
\begin{indentblock}
In this case, we let $X_{i+1} = (X_i \setminus \{u_j,v_j\})\cup \{v,w\}$.
By Proposition~\ref{prop:formula_diff_X}, we have
\begin{align*}
    |\diff_T(X_{i+1}) - \diff_T(X_i)| &= 2\left|\big(d^+(v)+d^+(w)\big) - \big(d^+(u_{j}) + d^+(v_j)\big)\right|\\ &\leq 6\epsilon(k+h)  + 4h +2.
\end{align*}
To see that the inequality holds, observe that, since $\{v,w\} \subseteq V_2$, $u_j\in V_1$, and $v_j\in V_3$, we have
\begin{align*}
    2(1-\epsilon)(k+h)-4h -2 &\leq d^+(v) + d^+(w)\leq 2(1+\epsilon)(k+h)\\
     \text{and}\hspace{2cm} 2k-1-\epsilon(k+h) &\leq d^+(u_j) + d^+(v_j)\leq 2k -1 + \epsilon(k+h).
\end{align*}
\end{indentblock}

\begin{case}{4}
    There exist $\{v,w\} \subseteq V_2$  and $j \in [r]$ such that $\{v,w\}\subseteq X_i \setminus Y$ and $\{u_j,v_j\}\subseteq Y \setminus X_i$.
\end{case}
\begin{indentblock}
Similarly to Case 3, we let $X_{i+1} = (X_i \setminus \{v,w\})\cup \{u_j,v_j\}$, and we have 
\[
|\diff_T(X_{i+1}) - \diff_T(X_i)| \leq 6\epsilon(k+h)  + 4h +2.
\]
\end{indentblock}

Note that, in every case, $\diff_T(X_i)$ and $\diff_T(X_{i+1})$ differ by at most $6\epsilon(k+h)+4h+2$. Moreover, repeating the process above, we eventually obtain $X_t = Y$, as at any step the value of $|X_i \cap Y|$ increases.
The result now follows from \Cref{lem:reconfiguration_lemma} applied with 
\[
c=3\epsilon (k+h)+2h+1 
\qquad
\text{and}
\qquad
\ell = k+h - \epsilon(k+h),
\]
up to reversing the sequence $X_1,\dots,X_t$. Note that \Cref{lem:reconfiguration_lemma} can indeed be applied as $\diff_T(X_1) = \diff_T(X) \geq \ell-c$ by Claim~\ref{claim:lb_X} and that $\diff_T(X_t)  = \diff_T(Y)\leq c-\ell \leq \ell+c$.
\end{proof}

\begin{lemma}
    \label{lemma:odd_even_even}
    Let $T$ be a tournament of odd order $n=2k+1$ with degree-partition $(V_1,V_2,V_3)$. If $|V_2|$ is even then $T$ admits a bisection $(X,Y)$ with $|\diff_T(X)| \leq k - \sqrt{2k} + 6$.
\end{lemma}
\begin{proof}
    Again, the result follows from \Cref{prop:upper_bound_rho} and \Cref{lemma:general_bound_odd} if $k \leq 18$, as in this case $k-\sqrt{2k}+6\geq k$. We thus assume that $k\geq 19$.
    
    Let $\epsilon = \sqrt{\tfrac{2}{k}}-\tfrac{6}{k}$. 
    We prove the existence of a bisection $(X,Y)$ such that 
    $|\diff_T(X)| \leq (1-\epsilon)k$.
    Straightforward calculations show that the function $x \mapsto \sqrt{2/x}-6/x$ is bounded above by $1/12$ over $\mathbb{R}^+$, so $\epsilon < 1/5$. Since $k\geq 19$, by Lemma~\ref{lemma:concentrated_degrees} we may assume that
    \begin{itemize}
        \item $V_1 = \{u\in V(T) : d^+_T(u) \leq \epsilon k\}$,
        \item $V_2 = \{u\in V(T) : (1-\epsilon)k\leq d^+_T(u) \leq (1+\epsilon)k\}$, and
        \item $V_3 = \{u\in V(T) : d^+_T(u) \geq (2-\epsilon)k\}$.
    \end{itemize}
    Note that $|V_1|\neq |V_3|$ as $|V_2|$ is even and $|V(T)|$ is odd.
    By directional duality (that is, up to considering the tournament obtained from $T$ by reversing every arc), we assume without loss of generality that $|V_1| > |V_3|$.
    
    Let $V_1'\subseteq V_1$ be an  arbitrary subset of $V_1$ of size $|V_1'| = |V_3|$.
    Let $v\in V_1\setminus V_1'$ be a vertex with maximum in-degree in $T[V_1\setminus V_1']$ and $W = V_1 \setminus (V_1' \cup \{v\})$. By \Cref{prop:mindegree_half}, $|N^-_T(v) \cap W| \geq \frac{1}{2}|W|$. 
    Let $T' = T[V_1'\cup V_2 \cup V_3]$ and $n' =2k'= |V(T')|$. Note that $n'$ is even, since $|V_2|$ is even and $|V_1'|= |V_3|$. 
    Let $h = \frac{1}{2}|W|$, and observe that $|W|$ is even too.
    
    Our goal is to show that $T-v$ admits a bisection $(X,Y)$ with $\diff_{T-v}(X)$ being close to $k$, that is $\diff_{T-v}(X)= k\pm O(\epsilon k)$. To do so, we first apply Lemma~\ref{lemma:unbalanced_cut_even} to $T'$, obtaining a bisection $(X',Y')$ with $\diff_{T'}(X')$ being close to $k$. We then show, using probabilistic arguments, that $(X',Y')$ can be extended to the desired bisection $(X,Y)$ of $T-v$.
    With $(X,Y)$ in hand, since $v\in V_1$ and $d^+_T(v)\leq \epsilon k$, we can finally add $v$ to $X$ to get a bisection $(X \cup \{v\},Y)$ with $|\diff_T(X\cup \{v\})|$ being at most $(1-\epsilon)k$.
    
    Our first goal is thus to apply Lemma~\ref{lemma:unbalanced_cut_even} to $T'$. We have 
    \[
        k' = \tfrac{1}{2}(2k+1 - |W|-1) = k -\tfrac{1}{2}|W|=k-h.
    \]
    Moreover,
    \begin{itemize}
        \item every vertex $u\in V_1'$ satisfies 
        $d^+_{T'}(u) \leq d^+_{T}(u) \leq \epsilon k = \epsilon(k'+h)$;
        
        \item every vertex $u\in V_2$ satisfies 
        \[
        d^+_{T'}(u) \leq d^+_{T}(u) \leq (1+\epsilon)k = (1+\epsilon)(k'+h)
        \]
        and
        \[
        d^+_{T'}(u) \geq d^+_{T}(u) - |W \cup \{v\}| \geq (1-\epsilon)k - 2h-1 =(1-\epsilon)(k'+h)- 2h-1;
        \]
        \item every vertex $u\in V_3$ satisfies 
        $d^-_{T'}(u) \leq d^-_{T}(u) = 2k-d^+_T(u) \leq \epsilon k = \epsilon(k'+h)$;
        \item $|V_1'| = |V_3| \leq |V_1 \setminus \{v\}| \leq 2\epsilon k = 2\epsilon (k'+h)$ by \Cref{prop:number_vertices_smalldegree} and the fact that $v\in V_1$; and
        \item we have 
        \[
        2\epsilon (k'+h) = 2\epsilon k <  (k-h)/2 = k'/2,
        \]
        where the inequality holds since $h= \frac{1}{2}|W| \leq \frac{1}{2}(|V_1|-1) \leq  \epsilon k$ by \Cref{prop:number_vertices_smalldegree} and $k> 5\epsilon k$ since $\epsilon < 1/5$, so $k\geq 4\epsilon k+h$.
    \end{itemize}
    The properties above show that we can apply \Cref{lemma:unbalanced_cut_even} to $T'$ with $h$. Therefore, $T'$ admits a bisection $(X',Y')$ such that 
    \begin{equation*}
        k' -4\epsilon(k'+h) -h-1 \leq \diff_{T'}(X') \leq k' + 2\epsilon(k'+h) +3h+1,
    \end{equation*}
    which, using the fact that $k = k'+h$, implies
    \begin{equation}
        \label{eq:bound_X2}
        k-4\epsilon k -2h - 1\leq \diff_{T'}(X')  \leq k +2\epsilon k + 2h +1.
    \end{equation}
    
    We now extend $(X',Y')$ into a bisection $(X,Y)$ of $T-v$, in such a way that $\diff_{T-v}(X)$ is as close to $\diff_{T'}(X')$ as possible. The following claim guarantees how close it can be.
    For the sake of better readability, let us define
    \[
        q(W) = e_T(W,X') - e_T(W,Y').
    \]

    \begin{claim}
        \label{claim:extending_X2_Y2}
        For every $0\leq \alpha \leq 2$, there exists a bisection $(X,Y)$ of $T-v$ such that 
        \[
        -\alpha \cdot \epsilon k \leq \diff_{T-v}(X) - \diff_{T'}(X') + q(W)  \leq  (2-\alpha) \epsilon k.
        \]
    \end{claim}
    \begin{proofclaim}
        We use the probabilistic method to show the existence of $(X,Y)$. 
        
        Recall that exactly one of $|V_1|$ and $|V_3|$ is even. Hence, $|V_1\setminus \{v\}|$ and $|V_3|$ have the same parity, and $|W|$ is even. 
        Let $M=(\{u_i,v_i\})_{i\in [h]}$ be an arbitrary perfect matching of $W$.
        For every $i\in [h]$, we pick $x_i \in \{u_i,v_i\}$ independently and uniformly at random, and we let $y_i$ be the other vertex, that is, $y_i$ is the unique vertex in $\{u_i,v_i\}\setminus \{x_i\}$.
        Let
        \[
        X_W = \{x_1,\ldots,x_h\}, \quad Y_W = \{y_1,\ldots,y_h\}, \quad X = X' \cup X_W, \quad \text{and} \quad Y= Y'\cup Y_W.
        \]
        By construction, $(X,Y)$ is a bisection of $T-v$.
        Let us evaluate the expectation of $\diff_{T-v}(X)$.
        By definition, we have
        \begin{align}
            \diff_{T-v}(X) = \diff_{T'}(X') &+ e_T(X_W, Y_W) - e_T(Y_W, X_W) \nonumber \\
            &+ e_T(X', Y_W) - e_T(Y_W,X')
            + e_T(X_W, Y') - e_T(Y',X_W).
            \label{eq:summing_diff_X}
        \end{align}
        To evaluate the expectation of $\diff_{T-v}(X)$, let us thus define 
        \begin{itemize}
            \item $Z_{W}=e_T(X_W, Y_W) - e_T(Y_W, X_W)$ and
            \item $Z_{W}'= e_T(X', Y_W) - e_T(Y_W,X')
            + e_T(X_W, Y') - e_T(Y',X_W)$.
        \end{itemize}
        First, it is straightforward to check that, for any integer $z$, $\PP(Z_{W} =z) = \PP(Z_{W} = -z)$. This implies that $\EE(Z_{W}) = 0$. 
        Let us now evaluate the expectation of $Z_W'$. We have 
        \begin{align*}
            Z_{W}' &= e_T(X', Y_W) - e_T(Y_W,X')
        + e_T(X_W, Y') - e_T(Y',X_W) \\
        &= |X'|\cdot |Y_W| - 2e_T(Y_W,X') + 2e_T(X_W, Y') -  |X_W|\cdot |Y'| &\text{since $T$ is a tournament,} \\
        &= 2(e_T(X_W, Y') - e_T(Y_W,X')), \label{eq:reexpress_Z_12}
        \end{align*}
        where the last equality holds as, by construction, $|Y_W| = |X_W|$ and $|Y'|=|X'|$.
        Observe that any vertex of $W$ belongs to $X_W$ with probability $1/2$. Hence, by linearity of the expectation,
        $
            \EE(e_T(X_W, Y')) = \tfrac{1}{2} e_T(W, Y')
        $
        and similarly
        $
            \EE(e_T(Y_W, X')) = \tfrac{1}{2} e_T(W, X')
        $.
        By linearity of the expectation, it follows that 
        \[
            \EE(Z_{W}') = e_T(W, Y') - e_T(W, X') = -q(W),
        \]
        and, by~\eqref{eq:summing_diff_X} together with $\EE(Z_W) = 0$, we obtain $\EE(\diff_{T-v}(X)) = \diff_{T'}(X')- q(W)$.
        This shows that there exist two bisections $(X,Y)$ and $(\tilde{X},\tilde{Y})$ of $T-v$, both extending $(X',Y')$, such that:
        \begin{enumerate}[label=(\alph*)]
            \item $\diff_{T-v}(X) \leq \diff_{T'}(X') - q(W)$;
            \label{enum:claim_prob:1}
            \item $\diff_{T-v}(\tilde{X}) \geq \diff_{T'}(X')-q(W)$; and
            \label{enum:claim_prob:2}
            \item for every $i\in [h]$, $|X\cap \{u_i,v_i\}| = |\tilde{X}\cap \{u_i,v_i\}| = 1$.
            \label{enum:claim_prob:3}
        \end{enumerate}
        
        By~\ref{enum:claim_prob:3}, there exists a sequence $X=X_1,\ldots,X_t=\tilde{X}$ such that, for every $i\in [t-1]$, $X_{i+1}$ is obtained from $X_i$ by swapping $u_j$ and $v_j$ for some $j\in [h]$. Therefore, by \Cref{prop:formula_diff_X}, for every $i\in [t-1]$, $\diff_{T-v}(X_i)$ and $\diff_{T-v}(X_{i+1})$ differ by at most 
        \begin{equation*}
            2\cdot\left| d^+_{T-v}(u_j) - d^+_{T-v}(v_j) \right| \leq 2\epsilon k,
            \label{eq:prob}
        \end{equation*}
        where the inequality holds since $W\subseteq  V_1$, so $w\in W$ satisfies $0\leq  d^+_{T-v}(w) \leq d^+_T(w) \leq \epsilon k$. 
        The claim now follows from \Cref{lem:reconfiguration_lemma} applied with 
        \[
        c=\epsilon k 
        \qquad
        \text{and}
        \qquad
        \ell = \diff_{T'}(X') -q(W) +(1-\alpha)\epsilon k.\qedhere 
        \]
    \end{proofclaim}

    Therefore, combining~\eqref{eq:bound_X2} and Claim~\ref{claim:extending_X2_Y2}, we obtain that, for every $\alpha \in \{0,2\}$, there exists a bisection $(X_\alpha,Y_\alpha)$ of $T-v$ such that 
    \begin{equation}
        \label{eq:comb_eq_claim}
        k-(4+\alpha)\epsilon k - 2h-1\leq \diff_{T-v}(X_\alpha) + q(W) \leq k+(4-\alpha)\epsilon k+2h+1
    \end{equation} 
    For every $\alpha \in \{0,2\}$, observe that adding $v$ to $X_\alpha$ yields
    \begin{align*}
        \diff_T(X_\alpha\cup \{v\}) &= \diff_{T-v}(X_\alpha) + |N_T^+(v) \cap Y_\alpha| - |N_T^-(v)\cap Y_\alpha|\\
        &=  \diff_{T-v}(X_\alpha) + 2|N_T^+(v) \cap Y_\alpha| - |Y_\alpha|&\text{since $T$ is a tournament,}\\
        &=  (\diff_{T-v}(X_\alpha) -k) + 2\cdot |N_T^+(v) \cap Y_\alpha| &\text{since $(X_\alpha,Y_\alpha)$ is a bisection of $T-v$}, 
    \end{align*}
    and since $v\in V_1$
    \[
        \diff_{T-v}(X_\alpha) - k\leq \diff_T(X_\alpha\cup \{v\}) \leq \diff_{T-v}(X_\alpha) -k +2\epsilon k.
    \]
    Combined with~\eqref{eq:comb_eq_claim}, for every $\alpha\in \{0,2\}$, there exists a bisection $(X_\alpha^\star,Y_\alpha^\star) = (X_\alpha\cup \{v\},Y_\alpha)$ such that
    \begin{equation}
        \label{eq:comb_eq_claim_adding_v}
        -(4+\alpha) \epsilon k - 2h-1\leq \diff_T(X_\alpha^\star) + q(W) \leq (6-\alpha)\epsilon k + 2h+1.
    \end{equation}
    
    Assume first that $q(W) \geq 0$, that is $e_T(W,X') \geq e_T(W,Y')$. Then, by~\eqref{eq:comb_eq_claim_adding_v}, there exists a bisection $(X_0^\star,Y_0^\star)$ of $T$ such that
    \[
        -4\epsilon k -2h-1 -|q(W)|\leq \diff_T(X_0^\star) \leq 6\epsilon k +2h+1.
    \]
    Otherwise, if $q(W) < 0$, then by~\eqref{eq:comb_eq_claim_adding_v}, there exists a bisection $(X_2^\star,Y_2^\star)$ of $T$ such that
    \[
        -6\epsilon k -2h-1 \leq \diff_T(X_2^\star) \leq |q(W)| + 4\epsilon k +2h+1.
    \]
    In both cases, since $|q(W)| \leq e_T(W,X'\cup Y')$ by definition, we deduce the existence of a bisection $(X,Y)$ of $T$ such that
    \[
        |\diff_{T}(X)| \leq \max\big\{6\epsilon k + 2h +1, e_T(W,X'\cup Y') + 4\epsilon k + 2h+1\}.
    \]
    Let us now examine how large $e_T(W,X'\cup Y')$ can be. 
    Recall that $|W| = 2h$ and that every vertex in $W\subseteq V_1$ has out-degree at most $\epsilon k$ in $T$. Therefore, 
    \[
        \epsilon k \cdot 2h \geq \sum_{w\in W}d^+_T(w) = \binom{2h}{2} + e_{T}(W,X'\cup Y') + |N^-_{T}(v) \cap W|.
    \]
    By choice of $v$, we have $|N^-_{T}(v) \cap W| \geq h$. It follows that $e_{T}(W,X'\cup Y') \leq \epsilon k \cdot 2h - 2h^2$,
    and therefore
    \[
        |\diff_{T}(X)| \leq \max\big\{6\epsilon k + 2h +1, \epsilon k \cdot 2h - 2h^2 + 4\epsilon k + 2h+1\}.
    \]
    Recall that $h=\frac{1}{2}|W|$ and that $|W|\leq 2\epsilon k$ by \Cref{prop:number_vertices_smalldegree} since $W\cup \{v\} \subseteq V_1$. Therefore, $0\leq h \leq \epsilon k$. Moreover, the function $h\mapsto \epsilon k \cdot 2h -2h^2+2h$ is maximised for $h=\frac{1}{2}(\epsilon k+1)$ over $\mathbb{R}$, so
    \[
        |\diff_T(X)| \leq \max \big\{8\epsilon k +1, \tfrac{1}{2}(\epsilon k)^2 + 5 \epsilon k + \tfrac{3}{2} \big\}.
    \]
    By choice of $\epsilon$, it is straightforward to check that this implies $|\diff_T(X)|\leq (1-\epsilon) k$. 
\end{proof}

We are finally able to derive Theorem~\ref{thm:bound_odd}, which we recall here for convenience.

\lowerboundoddbisection*

\begin{proof}
    Let $T$ be a tournament of odd order $n=2k+1$. If $n\leq 33$, then $\frac{1}{2}\sqrt{n}-3 \leq -\frac{1}{8}$ and the result follows directly from \Cref{thm:general_lower_bound}. We thus assume that $n\geq 34$.
    
    Let $(V_1,V_2,V_3)$ be the degree-partition of $T$. 
    Since $n$ is odd, either $|V_1|$, $|V_2|$, and $|V_3|$ are odd, or exactly one of them is odd. 
    Hence, by \Cref{lemma:even_odd_even,lemma:odd_odd_odd,lemma:odd_even_even}, there exists a bisection $(X,Y)$ of $T$ such that
    \[
        |\diff_T(X)| \leq \max \big\{\tfrac{2}{3}k+4, \tfrac{9}{10}k+1,  k-\sqrt{2k} + 6 \big\} = k-\sqrt{2k} + 6.
    \]
    By Proposition~\ref{prop:relation_d_and_diff}, it follows that
    \begin{align*}
        \minedges_T(X) &\geq \tfrac{1}{2}\Big(k(k+1) - k+\sqrt{2k} -6\Big)\\
        &= \tfrac{1}{8}n^2 - \tfrac{1}{4}n + \tfrac{1}{2}\sqrt{n-1} + \tfrac{1}{8}-3 \\
        &\geq \tfrac{1}{8}n^2 - \tfrac{1}{4}n + \tfrac{1}{2}\sqrt{n}-3,
    \end{align*}
    where in the last inequality we use that $\sqrt{n} - \sqrt{n-1} \leq \sqrt{34}-\sqrt{33} \leq 1/8$.
\end{proof}

\section{An even stronger lower bound for odd partitions}
\label{sec:lowerbound_odd_partition}

This section is devoted to the proof of \Cref{thm:lowerbound_odd_partition}.
We prove the following key lemma, from which we then easily derive \Cref{thm:lowerbound_odd_partition}.

\begin{lemma}
    \label{lem:lowerbound_odd_partition}
    There exists $n_0\in \mathbb{N}$ such that every tournament $T$ of odd order $2k+1 \geq n_0$ 
    admits a set of vertices $X$ such that 
    \[
     \big||X|-k \big| \leq \big(\tfrac{1}{4}k\big)^{1/3} + 6
        \qquad \text{and} \qquad |\diff_T(X)| \leq k -(2k)^{2/3}.
    \]
\end{lemma}
\begin{proof}
    We assume that $n_0$ is large enough so that all upcoming inequalities hold. 
    We let
    \[
    \epsilon = \left(\frac{4}{k}\right)^{1/3}
    \qquad 
    \text{and}
    \qquad
    h = \left\lceil \frac{1}{4}\cdot \frac{\epsilon^2k}{1-4\epsilon} + \frac{1}{2} \right\rceil.
    \]
    We prove that every tournament $T$ of order $2k+1$ admits a set $X$ with $\big||X|-k \big| \leq h$ and $|\diff_T(X)| \leq (1-\epsilon)k$.
    To see that this implies the result, observe that 
    \[
    \frac{1}{4} \cdot \frac{\left(\frac{4}{x}\right)^{2/3}x}{1-4\left(\frac{4}{x}\right)^{1/3}} - \left(\frac{1}{4}x\right)^{1/3} = \frac{4}{1-4^{4/3}\cdot x^{-1/3}} \ \xrightarrow[x\to +\infty]{} \ 4,
    \]
    so for $k$ large enough we have $h\leq \big(\tfrac{1}{4}k\big)^{1/3} + 6$.
    
    Assume for a contradiction that some tournament $T$ does not satisfy this statement. 
    Since $T$ is a counterexample, for every set $X$ with $\big||X|-k \big| \leq h$, we have that 
    $|\diff_T(X)| >(1-\epsilon)k $. In particular, this is true for every bisection $(X,Y)$.
    Let $(V_1,V_2,V_3)$ be the degree-partition of $T$.
    It follows from \Cref{lemma:concentrated_degrees} that
    \begin{itemize}
        \item $V_1 = \{v\in V(T) : d^+(v)  \leq \epsilon k\}$,
        \item $V_2 = \{v\in V(T) : (1-\epsilon)k \leq d^+(v)  \leq (1+\epsilon) k\}$, and
        \item $V_3 = \{v\in V(T) : d^+(v)  \geq (2-\epsilon) k\}$.
    \end{itemize}
    Moreover, since $|V(T)|$ is odd and $\frac{2}{3}k+4\leq \frac{9}{10}k +1 \leq (1-\epsilon)k$, by \Cref{lemma:even_odd_even,lemma:odd_odd_odd} we have that $|V_2|$ is even and exactly one of $|V_1|,|V_3|$ is odd.
    For every $i\in \{1,2,3\}$, let us fix an integer $\mu_i \in \mathbb{N}$ such that
    \[
        \big|\{v\in V_i : d^+(v) \leq \mu_i\}\big| \geq \tfrac{1}{2}|V_i| \qquad \text{and} \qquad \big|\{v\in V_i : d^+(v) \geq \mu_i\}\big| \geq \tfrac{1}{2}|V_i|.
    \]
    Note that there might be more than one possibility for the value of $\mu_i$, but we arbitrarily fix one of these.
    We further let
    \[
        S_{\mu} = \sum_{i\in [3]} \sum_{v\in V_i} |d^+(v) - \mu_i|.
    \]
    We now show that $S_\mu$ is small, hence implying that the out-degrees in $T$ are all close to $\mu_1$, $\mu_2$, or $\mu_3$.

    \begin{claim}
        \label{claim:bound_Smu}
        $S_{\mu} < \epsilon k$.
    \end{claim}
    \begin{proofclaim}
        We assume that $|V_1|$ is odd and $|V_3|$ is even. The other case can be proved in a similar way.
        
        Let $u^\star$ be an arbitrary vertex of $V_1$ with out-degree $\mu_1$, which exists by definition of $\mu_1$ and the fact that $|V_1|$ is odd.
        For every $i\in [3]$, we let $(L_i,R_i)$ be a partition of $V_i \setminus \{u^\star\}$ such that $|L_i|=|R_i|$, and for every $u\in L_i$, $v\in R_i$, we have
        $d^+(u) \leq \mu_i \leq d^+(v)$.
        Let finally $L= L_1\cup L_2 \cup L_3$ and $R= R_1 \cup R_2 \cup R_3$.

        We claim that $\diff_T(L \cup \{u^\star\}) \leq 0$. To see this, observe that, by \Cref{prop:formula_diff_X}, by definition of $(L,R)$, and using that $u^\star \in V_1$ has out-degree at most $\epsilon k$, we have
        \[
            \tfrac{1}{2}\diff_T(R) = \sum_{v\in R} (d^+(v) - k) \geq \sum_{u\in L} (d^+(u) - k) \geq \sum_{u\in L} (d^+(u) - k) + (d^+(u^\star) -k) = \tfrac{1}{2}\diff_T(L\cup \{u^\star\}).
        \]
        Since $R= V(T) \setminus (L\cup \{u^\star\})$, we have $\diff_T(R) = -\diff_T(L\cup \{u^\star\})$. It follows from the inequality above that $\diff_T(R) \geq 0$ and $\diff_T(L\cup \{u^\star\}) \leq 0$. 
        Using that $T$ is a counterexample, we further obtain the following.
        
        \begin{subclaim}
            \label{subclaim:diff_R_ustar}
            $\diff_T(R\cup \{u^\star\}) < 0$.
        \end{subclaim}
        \begin{proofsubclaim}
            Let $u_1,\dots,u_k$ be an ordering of $L$ with $d^+(u_1) \leq d^+(u_2) \leq \ldots \leq d^+(u_k)$ and $x_1,\dots,x_k$ be an ordering of $R$ with $d^+(x_1) \leq d^+(x_2) \leq \ldots \leq d^+(x_k)$. For every $i\in [k]$, observe that $\{u_i,x_i\}$ is included in $V_1$, $V_2$, or $V_3$, so $|d^+(u_i) - d^+(x_i)| \leq 2\epsilon k$.

            For every $0\leq i \leq k$, let $X_i = \{x_1,\dots,x_i\} \cup \{u_{i+1},\ldots, u_{k}\} \cup \{u^\star\}$. Observe that, by definition, we have $X_0  = L\cup \{u^\star\}$ and $X_k = R\cup \{u^\star\}$.
            Now, if $\diff_T(R\cup \{u^\star\}) \geq 0$, since $\diff_T(L\cup \{u^\star\}) \leq 0$ then by \Cref{lem:reconfiguration_lemma} applied with $\ell =0$ and $c=2\epsilon k$, there exists $i\in [0,k]$ such that 
            $|\diff_T(X_i)|\leq 2\epsilon k \leq (1-\epsilon )k$,
            a contradiction.
        \end{proofsubclaim}
        Hence, by Subclaim~\ref{subclaim:diff_R_ustar}, we have
        $\diff_T(R\cup \{u^\star\})  < -(1-\epsilon)k$,
        as $\diff_T(R\cup \{u^\star\})  \leq 0$ and $|R\cup \{u^\star\}| = k+1$. Moreover, we have $\diff_T(L) = - \diff_T(R\cup \{u^\star\}) > (1-\epsilon)k$ since $L = V(T) \setminus (R\cup \{u^\star\})$.
        It follows from these two inequalities that
        \begin{align*}
            S_\mu &= \sum_{i\in [3]}\Big(\sum_{v\in R_i}(d^+(v) - \mu_i) + \sum_{u\in L_i}(\mu_i- d^+(u))\Big) &\text{by definition of $S_{\mu}$, $\mu_i$, $L_i$, and $R_i$,}\\
            &= \sum_{i\in [3]}\Big(\sum_{v\in R_i}d^+(v) - \sum_{u\in L_i} d^+(u)\Big) &\text{since $|L_i|=|R_i|$,}\\
            &= \sum_{v\in R}(d^+(v) - k) - \sum _{u \in L} (d^+(u) - k)&\text{since $|L|=|R|$,}\\
            &= \tfrac{1}{2}\diff_T(R\cup \{u^\star\}) - (d^+(u^\star)-k) - \tfrac{1}{2}\diff_T(L) &\text{by \Cref{prop:formula_diff_X},}\\
            &< -(1-\epsilon)k - (d^+(u^\star)-k)\leq \epsilon k. &\qedhere
        \end{align*}
    \end{proofclaim}

    Since $S_\mu$ is small, it turns out that almost all vertices have out-degree precisely $\mu_2$. Let $U_2 = \{v\in V_2 : d^+(v) = \mu_2\}$.

    \begin{claim}
        \label{claim:size_U2}
        We have $|U_2| \geq 2k-5\epsilon k-1$.
    \end{claim}
    \begin{proofclaim}
        Let $V_2' = V_2\setminus U_2$. Since $\mu_2$ is an integer, and all out-degrees are integers, observe that $S_{\mu} \geq |V_2'|$. Therefore, by Claim~\ref{claim:bound_Smu} and Proposition~\ref{prop:number_vertices_smalldegree}, we have
        \begin{align*}
            |U_2| = (2k+1) - |V_2'| - |V_1\cup V_3| \geq (2k+1) - \epsilon k -2(2\epsilon k+1) = 2k-5\epsilon k -1.&\qedhere
        \end{align*}
    \end{proofclaim}

    Let $\rev{T}$ be the tournament obtained from $T$ by reversing every arc. Note that $T$ being a counterexample implies that $\rev{T}$ is also a counterexample. Note also that every vertex $v\in V(T)$ satisfies
    $d^+_T(v) = 2k-d^+_{\rev{T}}(v)$. Henceforth, up to considering $\rev{T}$ instead of $T$, we thus assume that $\mu_2 \geq k$. 
    
    From now on, let $r=|V_1|$ and $\lambda = \mu_2-k$. Observe that $\lambda \in \mathbb{N}$ by definition. We have the following upper bound.
    
    \begin{claim}
        \label{claim:bounds_lambda}
        $1\leq \lambda \leq r$.
    \end{claim}
    \begin{proofclaim}
        We have $\lambda \geq0$ by our assumption that $\mu_2\geq k$. 
        If $\lambda=0$, then $\mu_2=k$, and any set $X\subseteq U_2$ with $|X| = k$, which exists by Claim~\ref{claim:size_U2}, satisfies $\diff_T(X) = 0$ by \Cref{prop:formula_diff_X}, a contradiction. This shows $\lambda \geq1$.
        Finally, if $\lambda \geq r+1$ then we have
        \begin{align*}
            0 &= \tfrac{1}{2}\diff_T(V(T)) &\text{by definition of $\diff_T$,}\\
            &= \sum_{v\in V(T)}(d^+(v) - k)
            &\text{by \Cref{prop:formula_diff_X},}\\
            &\geq \sum_{v\in V_1\cup U_2\cup V_2' }(d^+(v) - k)
            &\text{since every $v\in V_3$ satisfies $d^+(v)\geq k$,}\\
            &\ge -rk  + \lambda\cdot |U_2| + \sum_{V_2'}(d^+(v) - k)\\
            &\ge -rk  + \lambda\cdot |U_2| + \sum_{V_2'}(d^+(v) - \mu_2)
            &\text{since $\mu_2\geq k$}\\
            &\ge -rk + \lambda \cdot |U_2|  - S_\mu
            &\text{by definition of $S_\mu$,}\\
            &\geq -rk + (r+1)\cdot (2k-5\epsilon k-1) - \epsilon k&\text{by Claims~\ref{claim:bound_Smu} and~\ref{claim:size_U2},}\\
            &\geq -rk+(r+1) \cdot k -\epsilon k &\text{for $k$ large enough.}\\
            &= (1-\epsilon)k >0,
        \end{align*}
        a contradiction. 
    \end{proofclaim}

    Let $v_1,\dots,v_r$ be an ordering of the vertices in $V_1$ such that $d^+(v_1) \leq \ldots \leq d^+(v_r)$. For every $0\leq i\leq r$ and $-h\leq j \leq h$, we let $X_{i,j}$ be a subset of $V(T)$ containing precisely $v_1,\ldots,v_i$ and an arbitrary subset of $U_2$ of size $k+j-i$. Note that this is possible as $i-j\leq r +h \leq 2\epsilon k+h +1 \leq k$, so $k+j-i\geq 0$, and
    \[
        |U_2| \geq 2k-5\epsilon k -1 \geq k + h \geq k+j-i.
    \]
    By construction, we have the following.

    \begin{claim}
        For every $0\leq i \leq r$ and $-h\leq j\leq h$, we have $\big||X_{i,j}|-k\big|\leq h$ and
        \[
            \tfrac{1}{2}\diff_T(X_{i,j}) = \sum_{a=1}^i d^+(v_a) - k\cdot i  + (k+j-i)\cdot \lambda.
        \]
    \end{claim}
    \begin{proofclaim}
        This is a direct consequence of the definition of $X_{i,j}$ and \Cref{prop:formula_diff_X}.
    \end{proofclaim}

    From now on, for every $0\leq i\leq r$ and $-h\leq j \leq h$, let 
    \[
        F_{i,j} = \tfrac{1}{2}\diff_T(X_{i,j}) = \sum_{a=1}^i d^+(v_a) - k\cdot i  + (k+j-i)\cdot \lambda.
    \]
    Observe that, for every $0\leq i\leq r$ and $-h\leq j\leq h$, since $\big| |X_{i,j}| - k\big| \leq h$  and $T$ is a counterexample, we have $|F_{i,j}| = \tfrac{1}{2}|\diff_T(X_{i,j})| > \tfrac{1}{2}(1-\epsilon )k$.
    Using that $F_{i,j}$ and $F_{i,j+1}$ do not differ too much, we obtain the following.
    \begin{claim}
        \label{claim:switching_i}
        There exists $0\leq i \leq r-1$ such that 
        \[
            F_{i,-h} > \tfrac{1}{2}(1-\epsilon )k 
            \qquad 
            \text{and}
            \qquad
            F_{i+1,h} < -\tfrac{1}{2}(1-\epsilon )k. 
        \]
    \end{claim}
    \begin{proofclaim}
        Let us first prove that $F_{0,0} \geq 0$ and $F_{r,0} \leq \epsilon k$. By definition, $F_{0,0} = k\lambda \geq 0$ by Claim~\ref{claim:bounds_lambda}, and we have
        \begin{align*}
            F_{r,0} &=\tfrac{1}{2}\diff_T(X_{r,0})\\
            &=\sum_{v\in X_{r,0}} (d^+(v)-k) &\text{by \Cref{prop:formula_diff_X},}\\
            &\leq \sum_{v\in X_{r,0}}(d^+(v)-k) + \sum_{v\in V_2\setminus X_{r,0}}(d^+(v) - \mu_2) + S_{\mu} &\text{by definition of $S_\mu$,}\\
            &\leq \sum_{v\in X_{r,0}}(d^+(v)-k) + \sum_{v\in V_2\setminus X_{r,0}}(d^+(v) - k) + \epsilon k &\text{as $\mu_2\geq k$ and by Claim~\ref{claim:bound_Smu},}\\
            &= \sum_{v\in V_1\cup V_2}(d^+(v) - k) + \epsilon k &\text{as $V_1\subseteq X_{r,0}$,}\\
            &\leq \sum_{v\in V(T)}(d^+(v) - k) + \epsilon k &\text{since every $v\in V_3$ has $d^+(v) \geq k$,}\\
            &=\tfrac{1}{2}\diff_T(V(T)) +\epsilon k &\text{by \Cref{prop:formula_diff_X},}\\
            &= \epsilon k &\text{by definition of $\diff_T$}.
        \end{align*}

    Let $0\leq i\leq r$ be the largest index with $F_{i,0} \geq 0$. Observe that $F_{i,0} > \tfrac{1}{2}(1-\epsilon)k$, for otherwise $X_{i,0}$ is a set of $k$ elements with $|\diff_T(X_{i,0})| \leq (1-\epsilon )k$.
    Since $F_{r,0} \leq \epsilon k$, we have $i\leq r-1$.

    We now deduce that $F_{i,-h}> \tfrac{1}{2}(1-\epsilon)k $. 
    Assume for a contradiction that $F_{i,-h} \leq  \tfrac{1}{2}(1-\epsilon)k$, which implies $F_{i,-h} < -\tfrac{1}{2}(1-\epsilon)k$.
    Next, observe that $F_{i,j}$ and $F_{i,j+1}$ differ by $\lambda$ by definition, so by Claim~\ref{claim:bounds_lambda} and \Cref{prop:formula_diff_X}, they differ by at most $\lambda \leq r \leq 2\epsilon k+1$. 
    Hence, by \Cref{lem:reconfiguration_lemma} applied with
    \[
        c = 2\epsilon k+1 \qquad \text{and} \qquad \ell = 0,
    \]
    there exists $-h\leq j\leq 0$ such that $|\diff_T(X_{i,j}) |\leq 2\epsilon k +1 \leq (1-\epsilon)k$,
    a contradiction. 
    The proof that $F_{i+1,h}<- \tfrac{1}{2}(1-\epsilon)k $ is done similarly, by noticing that $F_{i+1,0}\leq 0$ by choice of $i$, and applying \Cref{lem:reconfiguration_lemma} to the sequence $X_{i+1,0},\ldots,X_{i+1,h}$.
    \end{proofclaim}

    Let us fix an integer $0\leq i\leq r-1$ satisfying the statement of Claim~\ref{claim:switching_i}. Therefore, by definition, we have
    \[
        (1-\epsilon)k < F_{i,-h} - F_{i+1,h} = -d^+(v_{i+1}) - (2h-1) \lambda  +k,
    \]
    and therefore
    \begin{equation}
        \label{eq:upperbound_h}
        h < \frac{1}{2} + \frac{\epsilon k - d^+(v_{i+1})}{2\lambda}.
    \end{equation}
    If $\lambda^2 > \frac{1}{2}(1-\epsilon)k$, then we obtain that $h\in O(\epsilon \sqrt{k})$, which is a contradiction to the choice of~$\epsilon,h$.
    Henceforth, let us assume that $\lambda^2 \leq \frac{1}{2}(1-\epsilon)k$.
    Recall that $\lambda$ is an integer, and that $\lambda \leq r$ by Claim~\ref{claim:bounds_lambda}. This allows us to consider $F_{\lambda,0}$, which satisfies
    \[
        F_{\lambda,0} = \sum_{a=1}^\lambda d^+(v_a) -\lambda ^2 \geq - \lambda^2 \geq -\tfrac{1}{2}(1-\epsilon)k.
    \]
    Since $|\diff_T(X_{\lambda,0})| > (1-\epsilon)k$, this implies 
    \begin{equation}
        \label{eq:F_lambda_0}
        F_{\lambda,0} = \sum_{a=1}^\lambda d^+(v_a) -\lambda ^2 > \tfrac{1}{2}(1-\epsilon)k.
    \end{equation}
    Note that, by definition, $F_{i+1,0} \leq F_{i+1,h} < -\tfrac{1}{2}(1-\epsilon)k < F_{\lambda,0}$.
    Since the function $x\mapsto F_{x,0}$ is decreasing in $x$, this implies $\lambda \leq i$. It follows from the choice of the ordering $v_1,\ldots,v_r$ that
    \[
        d^+(v_{i+1}) \geq d^+(v_\lambda) \geq \tfrac{1}{\lambda}\sum_{a=1}^\lambda d^+(v_a) \underset{\eqref{eq:F_lambda_0}}{>} \frac{(1-\epsilon)k}{2\lambda} +\lambda \geq \frac{(1-\epsilon)k}{2\lambda},
    \]
    and in particular $\frac{1}{2\lambda} < \frac{d^+(v_{i+1})}{(1-\epsilon )k}$.
    It follows from~\eqref{eq:upperbound_h} that
    \[
        h < \frac{1}{2}+ \frac{(\epsilon k-d^+(v_{i+1}))d^+(v_{i+1})}{(1-\epsilon )k} \leq \frac{1}{2}+ \frac{(\epsilon k)^2}{4(1-\epsilon)k} = \frac{1}{2}+\frac{\epsilon^2k}{4-4\epsilon},
    \]
    where the second inequality holds as the function $x\mapsto (\epsilon k -x)x$ is maximised for $x=\epsilon k/2$. This contradicts the choice of $h$, and concludes the proof of the lemma.
\end{proof}

We now derive Theorem~\ref{thm:lowerbound_odd_partition} from \Cref{lem:lowerbound_odd_partition}. We first recall it here for convenience.

\lowerboundpartitionodd*

\begin{proof}
    Let us fix such a tournament $T$ and let $n=2k+1$. Up to increasing the constant in the $O(n^{1/3})$ term, we may assume that $n$ is large enough so that \Cref{lem:lowerbound_odd_partition} can be applied. Let then $X\subseteq V(T)$ be a set satisfying the statement of \Cref{lem:lowerbound_odd_partition}.
    Let $\ell \in \mathbb{Z}$ be the integer such that $|X| = k-\ell$, so by choice of $X$ we have $|\ell| \leq (\tfrac{1}{4}k)^{1/3}+6$. Therefore, by \Cref{prop:relation_d_and_diff},
    \begin{align*}
        \dicut(T) \geq \minedges_T(X) 
        &= \tfrac{1}{2} (k-\ell) (k+\ell+1) - \tfrac{1}{2}|\diff_T(X)|\\
        &\geq \tfrac{1}{2}k^2 - \tfrac{1}{2}|\ell|^2 - \tfrac{1}{2}|\ell| + \tfrac{1}{2}(2k)^{2/3}\\
        &\geq \tfrac{1}{2}k^2 +\tfrac{1}{2}\big(1-\tfrac{1}{8^{2/3}} \big) \cdot (2k)^{2/3} - O(k^{1/3})\\
        &\geq \tfrac{1}{8}n^2 - \tfrac{1}{4}n + \tfrac{3}{8} n^{2/3} - O(n^{1/3}),
    \end{align*}
    where in the last inequality we use that $(2k)^{2/3} = (n-1)^{2/3}$ and that $n^{2/3}-(n-1)^{2/3}$ is decreasing with $n$.
\end{proof}

\section*{AI disclosure}

The ideas for the constructions and proofs, as well as the writing, are due to the authors.
Artificial Intelligence was used for proofreading. 

\bibliographystyle{abbrv}
\bibliography{abbrv_refs}

\end{document}